\documentclass[11pt]{article}
\usepackage[utf8]{inputenc}
\usepackage[T1]{fontenc}

\usepackage{lmodern}
\usepackage{graphicx}
\usepackage{xspace}

\usepackage{amsfonts,amsmath,amssymb,amsthm,enumerate}

\usepackage{comment}
\usepackage{algorithm}
\usepackage{algpseudocode}

\usepackage{url}
\usepackage[bookmarks,colorlinks,linkcolor=blue]{hyperref}

\usepackage{fancyhdr}

\usepackage[a4paper,body={160mm,235mm},centering]{geometry}
\usepackage{enumitem}

\newcommand{\rset}{\mathbb{R}}

\newcommand{\ind}{\mathbf{1}}

\newcommand{\e}{\mathbb{E}}
\newcommand{\var}{\mathbb{V}}
\newcommand{\p}{\mathbb{P}}

\newcommand{\m}{\mathcal}
\newcommand{\mb}{\mathbb} 

\newcommand{\ov}{\overline}

\theoremstyle{plain}
\newtheorem{thm}{Theorem}
\newtheorem{lemme}[thm]{Lemma}
\newtheorem{prop}[thm]{Proposition}
\newtheorem{cor}[thm]{Corollary}
\theoremstyle{definition}
\newtheorem{df}{Definition}

\newtheorem{hyp}{Assumption}

\theoremstyle{remark}
\newtheorem{rem}[thm]{Remark}

\title{\bf Numerical scheme for optimal switching problem based on randomization}

\author{
Céline Labart$^{1,3}$
\and
Marie-Amélie Morlais$^{2,3}$
}

\date{This version: \today}

\usepackage{hyperref}
\begin{document}
\footnotetext[1]{CNRS, LAMA, Univ. Savoie Mont Blanc,
    France. celine.labart@univ-smb.fr}
\footnotetext[2]{LMM-IRA Le Mans Universit\'e. France. Marie$\_$Amelie.morlais@univ-lemans.fr}
\footnotetext[3]{The authors research has benefited from the support of the ANR Project ReLISCoP (ANR-21-CE40-0001).}
\maketitle

\begin{abstract}
In this paper we deal with a numerical method for solving optimal switching problems (OSP). Using the randomization method described in \cite{Fuhrman25}, we link the value function of the OSP to a non standard jump constrained BSDE. We propose a numerical method combining a backward discretization and a least square regression method to approximate the solution of the non standard BSDE. We provide a rate of convergence for our algorithm. Then, we apply our algorithm to numerical example with benchmark.  
  
\end{abstract}



\noindent The source code associated with our numerical implementations is hosted on the platform at the following URL: \url{https://plmlab.math.cnrs.fr/labart/osp_r#
}.

\section{Introduction} 
\label{sec:introduction}
The stochastic optimal switching problem (also referred as OSP later) has been deeply investigated during the two last decades by using both BSDE tools and advanced stochastic methods.
 Optimal switching is a specific management problem which consists in looking for optimal or (at least) approximate optimal management strategies: those strategies consist of pairs of random dates and regimes (adapted to some underlying filtration) standing for the best dates when the controller should switch (i.e the dates she should change the regime of the system) and the best regime she should select. A specificity of the reward functional associated with the OSP is the presence of switching costs which have to be paid when changing from one regime to another.\\
  Optimal switching problems arise in many applied fields, as real option pricings, finance and energy.
 Among pioneering works in the economic literature, the authors in \cite{BS_85} consider a two-modes switching problem describing the life cycle of an investment in the natural resource industry. In the mathematical literature, it has attracted a renewed and growing interest during the last decades: we may refer to \cite{ADPS_09}, \cite{EL-A.10}, \cite{EK_10}, \cite{GKP12}, \cite{HM_13}, \cite{IK_91}, \cite{LyVP07} and \cite{TY_99}, among those mainly using analytical methods (from PDE theory) and to \cite{DHP_09}, \cite{EL-A.13}, \cite{HJ_07}, \cite{HZ_10}, \cite{HT_10}, \cite{LN015}, \cite{LOO21} and \cite{Mar16} among those relying on BSDE theory and/or advanced stochastic tools (martingale methods, filtering methods, $ \cdots $).
 We also mention \cite{ACLP14}, \cite{CL08} and \cite{CL10} which present real-world applications of OSP in the energy field (gaz storage, hydropower plant management,...) and/or numerical studies.  We also refer to \cite[Chapter 5]{Pham09} for a survey of applications and results in this topic. For example, the management of a nuclear power plant with two regimes (on and off) is a specific OSP. In that latter case, it is quite natural to require the presence of non negative switching costs. These costs occur when the controller decides either to (re-)start or stop the plant.
 In some papers such as (\cite{EAHM25} or \cite{Mar16}), the assumption that the costs should be non negative is relaxed.
 In the practical case of the energy field, the non positivity of a penalty cost may occur when the controller is offered an incentive to switch (for instance, when using green sources of energy instead of fossil energy).\\

As common in the stochastic control literature, the controller tries to maximize some expected reward functionals which in the finite horizon case (with maturity $T$) is of the following type
\begin{align*}
	 J(\alpha) =\e
	 \left( g(X^{\alpha}_T,\alpha_T) +\int_0^T f(\alpha_s, X_s^{\alpha})ds - \sum_{n\ge 1} c(\eta_n,X^{\alpha}_{ \eta_n}, \beta_{n-1}, \beta_n)\mathbf{1}_{\eta_n <T}  \right)
\end{align*}
where
\begin{itemize}
\item $ \alpha=(\eta_n,\beta_n)_{n}$ is the strategy of the controller, ($\eta_n$) being a non decreasing sequence of random dates and $\beta_n $ the mode or regime chosen at time $\eta_n$;
\item  $X=(X^{\alpha}) $ is the controlled regime-switching diffusion in $\rset^d$ governed by

\begin{align*}
	dX^{\alpha}_t=b(X^{\alpha}_t,\alpha_t)dt + \sigma(X^{\alpha}_t,\alpha_t)dW_t,
\end{align*}
where $W$ is a standard $m$-dimensional Brownian motion.
In practical applications, $X$ can modelize the dynamics of gas (or electricity) price which influences the profit functional $J$;
\item  ($f$, $g$, $c$) stands for the triple of data associated with OSP: $g$ is the terminal reward, $f$ the instantaneous reward and $c$ the switching cost functional.
\end{itemize}

\indent Once the reward functional $J$ is defined for an appropriate
class of strategies, we introduce the initial value (at $t=0$) of our OSP by setting
\begin{align}\label{eq1}
	V_0=\sup_{\alpha \in  \m A} J(\alpha).
\end{align}
Above, $\m A$ stands for the set of admissible\footnote{Such a set requires to be fixed precisely and its definition shall be given in Section 2.} strategies
.\\
Similarly, when all data of the OSP are deterministic and the forward diffusion is of Markovian type, one can define the time-$t$ deterministic value functional $(t,x) \mapsto v_i(t,x)$ as follows
\begin{align}\label{eqt}
v_i(t,x) = \sup_{ \alpha \in \m A_{t, i} } J_t( \alpha) 
\end{align}
with the following initialization (at time $t$) of both
state and regime: $X_t = x$ and $\alpha_t=i$ and $ J_t(\alpha)$ defined by
\begin{align*}
J_t(\alpha) = \e  \left( g(X^{\alpha}_T,\alpha_T) +\int_t^T f(\alpha_s, X_s^{\alpha})ds -
\sum_{n\ge 1, \;\eta_n \ge t}
 c(\eta_n,X^{\alpha}_{ \eta_n}, \beta_{n-1}, \beta_n)\mathbf{1}_{\eta_n <T}  | X_t=x;\; \alpha_t= i
 \right) \end{align*}
 In such a Markovian framework of randomness and under \textit{standard} assumptions on the data, the value of optimal switching problems is known to be related via the dynamic programming equation approach to a system of variational inequalities with inter-connected obstacles of the form
\begin{align}\label{eq2}
	\min \{-\frac{\partial u_i}{\partial t}-b(x,i)\cdot D_x u_i-\frac{1}{2}\mbox{tr}(\sigma(x,i)\sigma(x,i)'D_x^2 u_i)-f(x,i), \;
	u_i-\max_{j \neq i}(&u_j-c(t,x,i,j))\}=0 \notag\\
	&  \mbox{on }[0,T)\times \rset^d,
\end{align}
together with the terminal condition $u_i(T,x)=g(x,i)$ for any $i \in A$ ($A$ denoting the set of modes or regimes).



\indent One of our main purposes is to solve numerically system \eqref{eq2} using a novel probabilistic representation of the value functional of the OSP. 
 For completeness, we provide a (brief) description of the numerical approaches we are aware of to solve system \eqref{eq2}. The (viscosity) solution of \eqref{eq2} being classically known to be related 
 with $v_i(t,x)$ in \eqref{eqt}, it can be solved by analytical methods. However these methods are known to require heavy computations, especially in high dimension. In order to circumvent this problem, we rely on a stochastic formulation of the problem: using the probabilistic representations of $V_0$ in \eqref{eq1} and of the time $t$-value in \eqref{eqt},
 these functionals can be implemented using Monte Carlo methods (\cite{Til93}). Several attempts have been made to improve this idea using regression: among them, one can cite
  \cite{BG97}, \cite{Car96}, \cite{HK04}, \cite{LS01}, \cite{Rog02} and \cite{TV99}. More general regression methods have been proposed the last decades. In \cite{ACLP14} (resp. \cite{CL08}), the authors use Monte-Carlo simulations and local (resp. global) polynomial bases in the regression step. In \cite{BCN23}, the regression step is done by using a deep learning algorithm. A comparison of regression methods can be found in \cite{AAO26} and \cite{LM_20}. In \cite{LM_20} the authors consider a setup where controls affect part of the state trajectory and compare several non-parametric regression approaches. In \cite{AAO26}, the authors consider an OSP in the specific case of a state process with jumps. They also study the performance of algorithms using different regression methods to approximate the value function (local regression method, tree-based method and neural network). We also refer to \cite{Mar16}, where the author uses a probabilistic approach to solve a finite-horizon discrete-time optimal switching problem for a model with a running reward, terminal reward and signed switching costs. \\

As an alternative to approximate the value function, we can use the link between OSP and multi-dimensional reflected BSDEs with oblique reflection. This has been proved in \cite{HZ_10} and \cite{HT_10} when the state process is uncontrolled and in \cite{EK_14b} when the state process is controlled but under several restrictions on the data of the problem (strong boundedness assumptions) which appears to be too restrictive in practice. In addition, the authors do not implement numerical schemes. \cite{CEK12} proposes a discretely obliquely reflected numerical scheme to solve such BSDEs but it is restricted to the case when $X$ is uncontrolled. Moreover, solving multi-dimensional reflected BSDEs still requires heavy computations. \\

In the present paper, we consider a recent theoretical approach of the problem known as the \textit{randomization} method. Such a method allows to represent the value function of an optimal control problem by a suitable BSDE with jump constraints. For more details, the interested reader is referred to \cite{BCFP_18} and to \cite{EK_10} where it is applied to the case of standard OSP. The associate BSDE is related to an auxiliary optimization problem which has the same value as the starting one. It works for a large class of control problems and provides a BSDE representation to many related PDEs of Hamilton-Jacobi-Bellman (HJB) type, even in the fully non linear case. In that latter case which is true in the present paper since both drift and volatility term of the diffusion process are regime-dependent, it avoids to use the theory of second order BSDEs (based on quasi sure analysis and thus highly technical). For the well-posedness of such a jump-constrained BSDE, we refer to \cite{EK_10}.
 The same \textit{randomized} method as in \cite{BCFP_18} is successfully extended to the case of an infinite set of modes in \cite{FM20} and the value function is again related to a BSDE with jump constraints. We also mention the paper \cite{DPW25} relying both on a randomized (or dual) formulation of the OSP and its link with policy gradient methods. Using an appropriate parameterization of the law of the dual control, they compute the derivative of the reward functional (w.r.t this parameter). This allows them to implement a numerical actor-critic algorithm whose output is the learned value functional and an approximate \textit{randomized} optimal control.

  In \cite{KLP_14}, the authors propose a probabilistic numerical scheme for fully nonlinear equation of HJB type associated to stochastic control problems by means of control randomization and BSDE with nonpositive jumps. Their explicit implementable scheme based on Monte-Carlo simulations and empirical regressions and the associated error analysis are presented in the companion paper \cite{KLP_15}. However their (jump) constraint is not as general as ours which, in our case, is due to the presence of (possibly random) switching costs. This latter fact implies that we need to adapt their numerical algorithm. \\

 Our main contributions are the following ones: gathering different results of the litterature, we provide a probabilistic representation for the value function of the OSP given by \eqref{eq1} by a non standard one-dimensional BSDE and extend the numerical scheme proposed in \cite{KLP_14} to the case of a BSDE with jump constraint (the jump constraint involving our random costs). We numerically implement two algorithms. Both are based on control randomization, Monte-Carlo methods and regression. The first one, inspired by \cite[Algorithm 2]{BP18} in the case of a BSDE with non positive jump constraint (associated with a more standard stochastic control problem), computes the value function. The second one, inspired by \cite[Algorithm 1]{LTCZC_15}, relies on the discrete-time version of the Bellman equation, the Longstaff-Schartz algorithm and a path recomputation step.

 To study the convergence of our numerical scheme, we use the results on the discrete time approximation of the OSP obtained in \cite{GKP12} and extend the results of \cite{ACLP14} in the case of a regime-dependent process to study the space discretization based on local basis regression. In \cite{GKP12}, the authors study a discrete time approximation of OSP  with regime-dependent state process. They analyze the rate of convergence when the switching costs depend or not on the state process. Next, by using dynamic programming equation satisfied by the value function, they propose a quantization algorithm for the space discretization of the discrete-time Euler state process. In \cite{ACLP14}, the authors present a numerical algorithm based on dynamic programming equation, Monte Carlo simulations and local basis regressions to solve the stochastic OSP in infinite horizon. They provide the rate of convergence of the method in terms of the time step used to discretize the problem, the number of Monte Carlo simulations used to approximate the conditional expectations, the size of the local hypercubes involved in the regressions and the truncating time horizon.

 Up to our knowledge, there does not exist any implemented numerical scheme associated with the non standard BSDE with jump constraint involving costs. Some ideas are provided in \cite{EK_10} where the authors suggest to use a penalized scheme (associated with the so-called penalized sequence of BSDEs whose solution converges monotonically to the one of the jump constraint BSDE) but they do not provide any implemented scheme and do not carry any theoretical study of the convergence.\\

 The outline of the paper is the following. Section \ref{sec:OSP} describes the optimal switching problem we study and it also gives and comments the various assumptions needed. The last paragraph presents both the time discretization and Euler approximation
  of the diffusion and recall the convergence results obtained in \cite{GKP12}. Section \ref{sec:randomization} presents the randomized control problem and establishes the link between the value function of the OSP and the solution of a randomized BSDE. Section \ref{sec:numerical_scheme} is devoted to the numerical scheme used to approximate the solution of the randomized BSDE and proves the convergence of the scheme with respect to the parameters involved in the approximation (time discretization, space localization, local regression and Monte-Carlo simulations) (see Theorem \ref{main_thm}). Finally, Section \ref{sec:practical_implementation} gives the pseudo-codes of our algorithms and shows their performance by providing numerical experiments for a standard Benchmark example (detailed in \cite{LyVP07} and \cite{Pham09}).

\paragraph*{List of notations}\hfill

$ \\ $ For sake of clarity, we provide a list of the main notations used throughout the paper. Two abstract filtered probability spaces $(\Omega, \mathbb{F}, \p, \m F=(\m F_t)_t) $ and $(\ov{\Omega}, \mathbf{G}, \ov{\p}, \ov{\m F}=( \ov{\m F}_t)_t)$ shall be referred to in the sequel.
We are also given two stochastic processes $W$ and $\mu$: $W$ is a Brownian motion $\m F$-adapted and $\mu$ is a Poisson random measure defined on another space $(\Omega^{'}, \mathbb{F}^{'}, \p^{'})$. The enlarged probability space is $\ov{\Omega} = \Omega \times \Omega^{'} $ and a natural choice of filtration and reference probability measure (which shall be clarified later) is $\ov{\m F} = (\m F^{W} \vee \m F^{\mu}) \vee \m N$ and $\ov{\p} = \p \otimes \p^{'} $. On the enlarged probability space, the extended processes $\ov{W} $ and $\ov{\mu} $ are again denoted by $W$ and $\mu$ (by abuse) and they are independent.\\
 In what follows, $T$ is a fixed deterministic time and all processes are considered on $[0,T]$ and $A := \{1, \cdots,m\}$ denotes the finite set of modes or regimes.\\
Throughout the paper, $C$ denotes a constant which may change from one line to another. We shall eventually precise its dependence with respect to any given parameter or with respect to the data of the optimal switching problem.  

The following notations will be used in the paper
\begin{itemize}
	\item $|\cdot |$ denotes the canonical Euclidean norm on $\rset^d$
	\item Let $A$ denote a finite set and let $\# A$ represent its cardinality.
 \item For any integer $p$, $p \ge 1$, and any random variable $X$, $\|X\|_p := \e \left( |X|^p\right)^{\frac{1}{p}} $
 \item  $\m P_{\mathbb{G}}$ (resp. $\m P_{\mathbb{F}}$, $\m P \m M(\mb F)$) stands for the $\sigma$-algebra of $\mb G$-predictable (resp. $\mb F$-predictable $\mb G$-progressive, $\mb F$-progressive) subsets of $\ov{\Omega} \times [0,T]$ (resp. subsets of $ \Omega \times [0,T]$).
 \item
  $\m S^2_{\mb G}$ (resp. $\m S^2_{\mb F}$) the set of real-valued càd-làg $\mb G$-adapted (resp. continuous $\mb F$-adapted) processes $Y=(Y_t)_{0<t<T}$ such that

\begin{align*}
	\|Y\|_{\m S^2}:=\left( \e(\sup_{0\le t \le T} |Y_t|^2)\right)^{\frac{1}{2}} <+\infty.
\end{align*}

 \item  $L^2(0,T)$ is the set of real-valued processes $\phi=(\phi_t)_{0\le t\le T}$ such that
\begin{align*}
	\|\phi \|_{L^2(0,T)}:=\left( \e(\int_0^T |\phi_t|^2dt)\right)^{\frac{1}{2}} <+\infty
\end{align*}
and $L^2_{\mb F}(0,T)$ (resp. $L^2_{\mb G}(0,T)$) is the subset of $L^2(0,T)$ consisting of $\m P \m M( \mb F)$-measurable (resp. $\m P \m M( \mb G)$-measurable) processes.

 \item $L^2_{\mb F}(W)$ (resp. $L^2_{\mb G}(W)$) is the set of $\rset^d$-valued $\m P_{\mb F}$-measurable (resp. $\m P_{\mb G}$-measurable) processes $Z=(Z_t)_{0 \le t \le T} \in L^2_{\mb F}(0,T)$ (resp. $L^2_{\mb G}(0,T)$).
 \item $L^2(\mu)$ is the set of $\m P_{\mb G} \otimes \sigma(A)$-measurable maps $U:\ov{\Omega} \times [0,T]\times A \rightarrow \rset$ such that
\begin{align*}
	\|U \|_{L^2(\mu)}:=\left( \e(\int_0^T \int_A |U_t(i)|^2  \Lambda(di)  dt)\right)^{\frac{1}{2}} <+\infty.
\end{align*}
with $ \Lambda(di)dt$ is the compensator of random measure $\mu$ 
where the compensator $\hat{\mu }$ of the Poisson random measure $\mu$ has the following form: $\hat{\mu}(di, dt) =  \Lambda(di)dt$. By definition, $\Lambda $ is the intensity measure on $A$ and it is such that the new measure $\tilde{\mu} $ defined by $\tilde{\mu}(ds,di) = \mu(ds,di) -\Lambda(di)ds $, is a martingale measure.
\item $A^2_{\mb F}$ (resp. $A^2_{\mb G}$) is the closed subset of $\m S^2_{\mb F}$ (resp $\m S^2_{\mb G}$) consisting of nondecreasing processes $K =(K_t)_{0\le t \le T}$ with $K_0=0$.
\end{itemize}


\section{Optimal Switching problem}\label{sec:OSP}

\subsection{Preliminaries: presentation}
Let describe formally the common features of the stochastic optimal switching problem (stochastic OSP in short) and give the precise form of the value functional of the OSP.  
 Below, all objects are introduced without precising their well-posedness (existence, measurability or integrability). The main assumptions and theoretical results are relegated to  subsection \ref{sec:assumptions}. \\
  The stochastic OSP is studied in a finite horizon setting where the time horizon (denoted by $T$) is both fixed and deterministic.\\

\noindent On the complete filtered probability space $(\Omega, \mathbf{F}, \p, \m F=(\m F_t)_t)$ we are given a Brownian motion $W$ supposed to be $ \m F$-adapted (the usual choice is $\m F = \m F^{W} \vee \mathcal{N},$ where $ \mathcal{N}$ consists of all $\p$-negligeable subsets of $\Omega$).

\begin{df}\label{eq:switchingstrat}
	A switching strategy $\alpha$ consists of a pair $(\eta_j, \beta_j)_j$ of sequences satisfying
	\begin{enumerate}
	\item $(\eta_j)_{j \in \mathbb{N}}$ is a nondecreasing sequence of (\textit{appropriately} adapted) stopping times valued in $\mathbb{R}^+$ ;
	\item  $(\beta_j)_{j \in \mathbb{N}}$ is a sequence such that, for each $j$, $\beta_j$ is valued in the finite set $A$ ($A$ is the set of modes or regimes).
	\end{enumerate}
	 We denote by $\m A$ (resp. by $\m A_{t, i}$) the set of \textit{admissible}\footnote{A definition adapted to our setting and ensuring precise estimates is given later.} strategies (resp. the subset of strategies starting from state $i \in A$ at time $t$ (i.e. $(\eta_0, \;\beta_0)= (t, i)$)). For $\alpha=(\eta_j,\beta_j)_{j \in \mathbb{N}}$, we also introduce $ N_T(\alpha)$ the (random) number of switches before $T$
	\begin{align}\label{eq:nbswitching_timeT}
		 N_T(\alpha)= \# \{ k \in \mathbb{N}^* : \eta_k < T\}. 
	\end{align}
\noindent To any switching strategy $\alpha=(\eta_j,\beta_j)_{j \in \mathbb{N}} \in \m A$, we associate the state process $(\alpha_s)_{s \in [0,T]}$ defined as follows on $[0, \; T[$

	\begin{align}\label{eq-strat}
		\alpha_s=\beta_0 \ind_{[0,\eta_1)}(s)+\sum_{n = 1}^{+\infty}\beta_n \ind_{[\eta_n \wedge T,\eta_{n+1} \wedge T[ }(s), \;0\le s < T,
	\end{align}
	and $\alpha_T  = \alpha_{T-} $ with $\displaystyle{\alpha_{T-}  = \lim_{ s \to T, \; s <T} \alpha_s  } $.\\
 By definition, $\alpha_s$ indicates the current regime (at time $s$) of the system.
\end{df}
The definition of $\alpha$ at time $T$ is not necessary (in practice). To be well-posed as defined above, it requires that the left-limit in (\ref{eq-strat}) exists (we refer to point 3.(ii) in Remark \ref{admiss-strat} below).

\begin{rem}\label{admiss-strat} $ \\ $
  \begin{enumerate}
  \item  With a slight abuse of notation, the piecewise constant process associated with strategy $\alpha = (\eta_j, \beta_j)_{j \in \mathbb{N}}$ is again denoted by $\alpha =(\alpha_t)_t$. There is an obvious one-to-one correspondence between these two objects.

  \item In what follows, we make more precise our definition of two \textit{admissible sets} $\mathcal{A}_{t,i} $ and $\mathcal{A}_{t,i}^K $ ($K$ being a constant) of strategies. This shall be crucial to derive later growth properties of the value functional of the OSP. In particular, we provide conditions ensuring that, for any \textit{admissible} strategy $\alpha$, $N_T(\alpha)$ is $\mathbb{P}$-a.s. finite.

\item The $\mathbb{P}$-a.s. finiteness of $N_T(\alpha)$ is not a strong assumption. In our study, we  deeply rely on the existence of precise bounds for $\e \big( |N_T^{\alpha}|^2 \big)$ which is stronger. 
  \begin{itemize}
 \item[(i)] In some papers (motivated by real-life applications), the authors usually introduce the notion of time-delay $\delta$ with $\delta > 0$ between two stopping (or intervention) times $ \eta_{j+1} - \eta_j \ge \delta$ which, in finite horizon $T$, implies that $N_T(\alpha)$ is finite and bounded (by $\frac{T}{\delta}$). We do not want to impose such a restriction since it incurs extra difficulties to apply the randomization method. 
 \item[(ii)] The authors in \cite{FM20} rather assume that any admissible strategy is such that $ (\eta_k)_k$ is increasing (instead of nondecreasing) and $\eta_k \rightarrow \infty$. It implies both the $\mathbb{P} $-a.s. finiteness of $ N_T(\alpha)$ and the fact that $ \alpha_{T-}(\omega) = \beta_{N_T(\alpha)(\omega)}$, $\mathbb{P}$-a.s: indeed $(\eta_n \wedge T)_n$ becomes stationary ($\mathbb{P}$-a.s.) and equal to $T$. As in \cite{GKP12} and thanks to items 3-4-5 in Assumptions \ref{hyp:f-g-cout} (see subsection \ref{sec:assumptions}), we can restrict to this latter case. Since any optimal admissible strategy has to satisfy the desired properties, restricting our admissibility set to those strategies does not modify the value function. 
 \end{itemize}

  \end{enumerate}
\end{rem}

\begin{df}\label{eq:controlledX_and_totalcost}

Let fix an \textit{admissible} strategy $\alpha$ and consider the following controlled SDE on the interval $[0,T]$
\begin{align}\label{eq-X}
	dX_s^{\alpha}=b(s,X^{\alpha}_s,\alpha_s)ds + \sigma(s,X^{\alpha}_s,\alpha_s)dW_s, \;0\le s \le T,
\end{align}
with a given initial condition $X^{\alpha}_0=x_0 \in \rset^d$ and $W$ is a $m$-dimensional Brownian motion. $b(t,\cdot,i)$ $\m P\m M(\m F)\otimes \m B(\rset^d)$-measurable and $\sigma(t,\cdot,i)$ is $\m P\m M(\m F)\otimes \m B(\rset^{d\times m})$-measurable for any $i \in A$.
 
\end{df}

\noindent Finally let introduce the triple of data associated with the OSP: let $f$, (resp. $g$ and $c$) be a functional of $(t, x,i)$ (resp. functionals of $(x,i)$ and $(t,x,i,j)$) such that
\begin{itemize}
 \item $(t,x) \mapsto f(t,x,i) $ stands for instantaneous profit generated at time $t$ when the diffusion is in state $x$ and mode equal to $i$;
	\item $(x,i) \mapsto g(x,i)$ stands for final profit/reward at terminal time $T$;
 \item $ ( t,x, i,j) \mapsto c(t,x, i,j) $ is the cost incurred when switching from mode $i$ to mode $j$ at time $t$ and when diffusion is in state $x$.
\end{itemize}

The expected total profit over $[0,T]$ for running the system with the admissible switching control $\alpha=(\eta_n,\beta_n)_n \in \mathcal{A}$ is given by

\begin{align*}
J_0(\alpha)=\e \left( g(X^{\alpha}_T,\alpha_T) + \int_0^T f(s, X^{\alpha}_s,\alpha_s,)ds
       -  \sum_{j \ge 1} \ind_{\eta_j <T} c(\eta_j,X^{\alpha}_{\eta_j},\beta_{j-1},\beta_j)  \right).
\end{align*}
\noindent The maximal profit is thus defined by $V_0$
\begin{align}\label{eq:init_value}
V_0  =  v_i(0, x) = \sup_{\alpha \in  \m A_{i} }J_0(\alpha)
\end{align} 

\noindent Let us now introduce the dynamic version of Definition \ref{eq:controlledX_and_totalcost}.
\begin{df}\label{eq:dynamic_controlledX_and_totalcost}

Let fix an \textit{admissible} strategy $\alpha$ and consider the following controlled SDE on the interval $[t,T]$
\begin{align}\label{eq-X-d}
	dX_s^{t,x,\alpha}=b(s,X^{t,x,\alpha}_s,\alpha_s)ds + \sigma(s,X^{t,x,\alpha}_s,\alpha_s)dW_s, \;t\le s \le T,
\end{align}
assuming that both $X^{t, x, \alpha}_t=x \in \rset^d$ and $ \alpha_t = i$ ($i$ in $A$) hold at time $t$.
 We also define the cumulative cost process $C^{t,x,\alpha} $ as follows
	\begin{align}\label{cumul-process}
		C^{t,x,\alpha}_s:=\sum_{j=1}^{+\infty} c(\eta_j,X^{t,x,\alpha}_{\eta_j},\beta_{j-1},\beta_j)
		\ind_{\eta_j \wedge T \;  \le  \; s \wedge T},
	\end{align}
where any strategy $ \alpha$ is now restricted to be in the set $\m A_{t,i} $ which we introduce below.
\end{df}

\begin{df}
For $(t,i) \in [0,T]\times A$, the set $\m A_{t,i}$ of \textit{admissible} strategies starting from state $i$ at time $t$ is defined by
\begin{align*}
	\m A_{t,i}=\{\alpha=(\eta_j,\beta_j)_j \in \m A \; |\;  \eta_0=t, \beta_0=i, \e(|C_{T}^{t,x,\alpha}|^2)<\infty \}.
\end{align*}
\end{df}

\noindent The time-$t$ value functional associated with the OSP we are interested in 
is defined by
\begin{align}\label{eq:timet_valuefunction}
 \nonumber  v_i(t, x) :=  & \\ 
\; \;  \sup_{\alpha \in  \m A_{t, i} }  & \underbrace{ \e \left( g(\alpha_T, X^{t,x,\alpha}_T ) +  \int_t^T f(r, X^{t,x,\alpha}_r,\alpha_r)dr
  - \sum_{j \ge 1} \ind_{t\le \eta_j <T} c(\eta_j,  X^{t,x,\alpha}_{\eta_j},\beta_{j-1},\beta_j)   \right)
  }_{  = J_t(\alpha)}
\end{align}

\noindent In Definition (\ref{eq:timet_valuefunction}), we insist on the dependence with respect to $i$, $t$ and $x$. The main reason is that, under appropriate hypotheses, we are able to obtain quantitative bounds for $v_i(t,x)$ depending on the data of the OSP and, in particular, one proves a linear growth property with respect to $x$.

\subsection{Main hypotheses and first known results}\label{sec:assumptions}

\noindent Throughout the remaining part of this paper, the following standing Assumptions (denoted below by \ref{hyp:b_sigma}, \ref{hyp:f-g-cout} and \ref{hyp:f-g-cout-i}) are in force

\begin{hyp}\label{hyp:b_sigma}\hfill
	\begin{enumerate}
		\item $b(\cdot,0_d,\cdot)$ and $\sigma(\cdot,0_d,\cdot)$ satisfy
		\begin{align*}
		 	\max_{j \in A} \sup_{0\le t \le T} (|b(t,0_d,j)|+|\sigma(t,0_d,j)|) < \infty
		\end{align*}
		where $0_d$ denotes the null vector of dimension $d$.
		\item $b$ and $\sigma$ are Lipschitz continuous w.r.t $x$ with Lipschitz constant $L_b$ and $L_{\sigma}$.
	\end{enumerate}
\end{hyp}

\begin{hyp}\label{hyp:f-g-cout}\hfill
	\begin{enumerate}
		\item $f$, $g$ and $c$ are Lipschitz continuous in $x$ with Lipschitz constants $L_f$, $L_g$ and $L_c$.
		\item $f(\cdot,0_d,\cdot)$ and $g(0_d,\cdot)$ satisfy
		\begin{align*}
		 	\max_{j \in A} \sup_{0\le t \le T} (|f(t,0_d,j)|+|g(0_d,j)|) < \infty
		\end{align*}
		and we denote $f_0:=\max_{j \in A} \sup_{0\le t \le T} |f(t,0_d,j)|$ (the same notation holds for $g$).

		\item $c(t,x,i,i)=0$ for $0\le t \le T$, for all $x \in \rset^d$ and for all $i \in A$, 
		\item $\inf_{t\in [0,T],x \in \rset^d} c(t,x,i,j) \ge \rho >0$ for all $(i,j)\in A^2$ s.t. $i \neq j$,
		\item $\inf_{t\in [0,T],x \in \rset^d} c(t,x,i,j) + c(t,x,j,l) -c(t,x,i,l) >0$ for all $(i,j,l)\in A^3$ s.t. $i \neq j$, $j \neq l$
		\item the terminal condition $g$ satisfies the following structural condition 
		\begin{align*}
			g(x,i)\ge \max_{j \in A} \{g(x,j)-c(T,x,i,j)\}
		\end{align*}
		for all $(x,i)\in \rset^d \times A$.
	\end{enumerate}
	
\end{hyp}

\begin{rem}
$ \\ $
   \begin{itemize} 
  \item The (triangular) inequality in point 5. above is standard. It intuitively means that it is always sub-optimal to make two (or more) instantaneous switchings since such a strategy would incur a greater cost. Without loss of generality, one can thus restrict the admissible set of strategies to those such that $(\eta_j)_j$ is increasing (instead of nondecreasing).
 \item Previous Assumption \ref{hyp:f-g-cout} also ensures that both $J_0(\alpha)$ (resp. $J_t(\alpha)$) introduced in (\ref{eq:init_value}) (resp. in \ref{eq:timet_valuefunction}) and admit explicit upper bounds. These bounds can be chosen independently of the choice of $\alpha $ either in $\mathcal{A}_{i}$ or in $\mathcal{A}_{t,i}$.
 As a result, using both Lemma \ref{lem:Lp_estimates_X}, the linear growth of $f$, $g$ and the positivity of the costs, one gets
 \begin{align}\label{eq:vi_growth}
 |v_i(t,x)|= |\sup_{\alpha \in \m A_{t,i}} J_t(\alpha)| \le C (1+|x|).
  \end{align}
  \end{itemize}
\end{rem}

\begin{hyp}\label{hyp:f-g-cout-i}
	$g$ and $c$ are Lipschitz continuous in $i$ : there exists a constant $L_0$ such that 
	\begin{align*}
		|g(x,i)-g(x,j)|+|c(t,x,i,k)-c(t,x,j,k)| \le L_0|i-j|,
	\end{align*}
	for all $(t,x,k) \in [0,T] \times \rset^d \times A$.
\end{hyp}

The next lemma provides a standard (existence and uniqueness) result for the SDE (\ref{eq-X-d}) which describes the dynamics of the forward controlled process $X$.

\begin{lemme}{\cite[Lemma 2.1]{GKP12}}\label{lem:Lp_estimates_X}
 Under standard Assumptions \ref{hyp:b_sigma} on $b$ and $\sigma$, it holds 
 \begin{enumerate}
 \item[(i)] For any admissible strategy $\alpha$ (either in $\mathcal{A}_{i} $ or $ \mathcal{A}_{t,i}$), there exists a unique strong solution $X^{t,x,\alpha}$ to the SDE (\ref{eq-X-d}).
  \item[(ii)]  For all $p \ge 1$, there exists a positive constant $C_p$ s.t. 
	\begin{align*}
		\sup_{\alpha \in \m A_{t,i}} \|\sup_{s \in [t,T]} |X^{t,x,\alpha}_s| \|_p \le C_{p}(1+|x|),
	\end{align*}
	for all given $(t,x,i)$ in $ [0,T] \times \rset^d \times A$. 
	\end{enumerate}
\end{lemme}

\noindent As announced previously, we clarify the set of admissible strategies we shall consider. For any fixed date $t$ and mode $i$ in $ [0,T]\times A$, we fix $K$ and denote by $\m A_{t,i}^K$ the subset of $\m A_{t,i} $ defined as follows
\begin{align}\label{eq:admissibility}
	\m A_{t,i}^K=\{\alpha=(\eta_j,\beta_j)_j \in \m A_{t,i} \;:\; \e (|C_{T}^{t,x,\alpha}|^2)< K(1 +|x|^2) \}.
\end{align}


\noindent Referring to Proposition 2.1 in \cite{GKP12} and under our standing Assumptions,
 one obtains the existence of some positive constant $K$ (denoted as $K_2$ in \cite{GKP12})
 such that the supremum in Definition of the time-$t$ value functional $v_i(t,x)$
 can be restricted to $	\m A_{t,i}^K $.\\
 For sake of clarity, we now assume that the constant $K$ is fixed and we again denote the admissibility set by $ \mathcal{A}_{t,i}$ (instead of $\m A_{t,i}^K $).\\

\noindent A direct consequence (also pointed in Remark 2.1 in \cite{GKP12}) is that, under point 4. in Assumption \ref{hyp:f-g-cout} it holds that $ C_T^{t,x,\alpha} \ge \rho N_T(\alpha) $ which thus gives
  $$ \e \big( |N_T(\alpha)|^2 \big)   \le \frac{ \e \big( |C_T^{t,x,\alpha}|^2 \big) }{ \rho^2  } \le \frac{K}{\rho^2} (1+ |x|^2).  $$
This last property implies the $\mathbb{P}$-a.s. finiteness of $ N_T(\alpha)$. Thanks to Markov inequality, we obtains 
$$ \displaystyle{\forall \; m \in \mathbb{N}, \quad \quad  \mathbb{P}(N_T(\alpha) \ge m)  \le \frac{ C}{m^2}(1+ |x|^2), \quad\;  \textrm{with} \; C = \frac{K}{\rho^2 } },$$
 which holds for any admissible strategy $ \alpha$. This constant $C$ depends only on the constants related with either $b$, $\sigma$ or related with the data ($f$, $g$, $c$) in Assumptions \ref{hyp:b_sigma} and \ref{hyp:f-g-cout} and not on $x$.

\noindent Using the same methodology as in \cite{GKP12}, we proceed with standard approximations of $v_i :(t,x) \mapsto v_i(t,x)$:
\begin{enumerate}
 \item we replace $v_i$ by $v_i^h$ introducing a time discretization step;
 \item we replace $v_i^h$ by $\bar{v_i}^h$ replacing the exact forward diffusion process $X$
  by its standard approximation (via the Euler-Maruyama scheme).
\end{enumerate}
For sake of completeness, these two approximations are presented and known results are given.
\subsection{Time Discretization}
We consider the time discretization of $[0,T]$ with time step $h=\frac{T}{N}$ and partition $\mathbb{T}_h=\{t_k=kh,k=0,\cdots,N\}$. For $(t_k,i) \in \mathbb{T}_h \times A$, we denote by $\mathcal{A}^h_{t_k,i}$ the set of admissible switching controls $\alpha=(\eta_n,\beta_n)_n$ in $\m A_{t_k,i}$ such that $(\eta_n)_n$ are valued in $\{q h,q=k,\cdots,N\}$, and we consider the value function for the discretized optimal switching problem 
\begin{align}\label{v_ih}
v_i^h(t_k,x)=\sup_{\alpha \in \m A^h_{t_k,i}} \e \left( \sum_{q =k}^{N-1} f(t_{q},X^{t_k,x,\alpha}_{t_{q}},\alpha_{t_{q}})h + g(X^{t_k,x,\alpha}_{t_N},\alpha_{t_N})-\sum_{n=1}^{N_T(\alpha)} c(\eta_n, X^{t_k,x,\alpha}_{\eta_n}, \beta_{n-1},\beta_n)\right),
\end{align}
for any $(t_k,x,i) \in \mathbb{T}_h \times \rset^d \times A$. 
\begin{rem}
Following the proof of \cite[Theorem 3.2]{GKP12} (Step 1), it does not modify the value in the l.h.s. in \eqref{v_ih} to take the supremum over $\m A^{h,K}_{t_k,i}(x)=\{\alpha \in \m A^h_{t_k,i} \mbox{ s.t.
} \e|N_T(\alpha)|^2 \le K(1+|x|^2) \}$, where $K$ depends only on some constants related to the data of the OSP ($b, \;\sigma, \;f,\; g$ and $c$) and not on $h$. It implies that, for any admissible strategy $\alpha$, $\alpha \in \m A^{h,K}_{t_k,i} $,  $N_T(\alpha)<+\infty$ $\p$-a.s.
\end{rem}

\begin{thm}{\cite[Theorem 3.1]{GKP12}} \label{thm:erreur_vi_vih}
	Under Assumptions \ref{hyp:b_sigma} and \ref{hyp:f-g-cout}, there exists a positive constant $C$ (not depending on $h$) such that
	\begin{align*}
		|v_i(t_k,x)-v_i^h(t_k,x)|\le C(1+|x|^{5/2})\left(h\log\left(\frac{2T}{h}\right)\right)^{\frac{1}{2}},
	\end{align*}
	for all $(t_k,x,i) \in \mathbb{T}_h \times \rset^d \times A$. 
\end{thm}



\subsection{Euler discretization}

We now approximate the continuous-time and controlled diffusion $(X^{t,x,\alpha}_s)_{t \le s \le T}$ by a discrete time and controlled Markov chain following an Euler type scheme. For any $(t_k,x,i) \in \mathbb{T}_h \times \rset^d \times A$ and $\alpha \in \m A^h_{t_k,i}$, we introduce $(\overline{X}^{h, t_k,x,\alpha}_{s})_{t_k \le s \le T}$ defined by 
\\


\begin{align*}
	&d\overline{X}^{h, t_k,x,\alpha}_{s}=b(\pi(s),\overline{X}^{h,t_k,x,\alpha}_{\pi(s)},\alpha_{\pi(s)})ds + \sigma(\pi(s),\overline{X}^{h,t_k,x,\alpha}_{\pi(s)},\alpha_{\pi(s)})dW_s, \;t_k \le s \le T,\\
	&\overline{X}^{h,t_k,x,\alpha}_{t_k}=x
\end{align*}
where $\pi(s):=\max\{t \in \mathbb{T}_h : t\le s\}$.
\begin{lemme}{\cite[Equations (3.10) and (3.11)]{GKP12}}\label{lem1}
	For all $p \ge 1$, there exists a positive constant $C_p$ such that
	\begin{align*}
	\sup_{\alpha \in \m A^h_{t_k,i}} \| \max_{l=k,\cdots,N} |\ov{X}^{h,t_k,x,\alpha}_{t_l}| \|_p \le C_p(1+|x|)
	\end{align*}
	and
\begin{align*}
	\sup_{\alpha \in \m A^h_{t_k,i}} \| \max_{l=k,\cdots,N} |X^{t_k,x,\alpha}_{t_l}-\ov{X}^{h,t_k,x,\alpha}_{t_l}| \|_p \le C_p(1+|x|)\sqrt{h}.
\end{align*}

\end{lemme}

We consider the value function associated with the Euler controlled Markov chain
\begin{align}\label{v_barre_ih}
\overline{v}_i^h(t_k,x)=\sup_{\alpha \in \m A^h_{t_k,i}} \e \left( \sum_{q =k}^{N-1} f(t_{q},\overline{X}^{h, t_k,x,\alpha}_{t_{q}},\alpha_{t_{q}})h + g(\overline{X}^{h,t_k,x,\alpha}_{t_N},\alpha_{t_N})-\sum_{n=1}^{N_T(\alpha)} c(\eta_n, \overline{X}^{h, t_k,x,\alpha}_{\eta_n}, \beta_{n-1},\beta_n)\right),
\end{align}
for any $(t_k,x,i) \in \mathbb{T}_h \times \rset^d \times A$. 

\begin{rem}\label{rem1}
	Following the proof of \cite[Theorem 3.2]{GKP12} (see Step 1), the supremum in \eqref{v_barre_ih} can be taken over
	$\m A^{K,h}_{t_k,i}(x)=\{\alpha \in \m A^h_{t_k,i} \mbox{ s.t.
} \e|N_T(\alpha)|^2 \le K(1+|x|^2) \}$ for some constant $K$ independent of $h$.
From now and throughout the rest of the paper, the constant $K$ is fixed so that both \eqref{v_ih} and \eqref{v_barre_ih} hold.
\\

\end{rem}

\begin{prop}\label{prop:linear_growth_vbarre_ih} Let us assume \ref{hyp:b_sigma} and \ref{hyp:f-g-cout}.
	The function $x \longmapsto \overline{v}_i^h(t_k,x)$ satisfies a linear growth condition, i.e. there exists a constant $C$ such that
	\begin{align*}
		|\overline{v}_i^h(t_k,x)|\le C(1+|x|),
	\end{align*}
for all $(t,x,i) \in [0,T] \times \rset^d \times A$.
\end{prop}

\begin{proof}
	We refer to the proof of \cite[Lemma 2.2]{GKP12}. We easily adapt their proof to the discrete case.
\end{proof}

\begin{prop}\label{prop:local_lip_vbarre_ih} Under Assumptions \ref{hyp:b_sigma} and \ref{hyp:f-g-cout}, the function $x \longmapsto \overline{v}_i^h(t_k,x)$ is locally Lipschitz in $x$, i.e. there exists $C>0$ (depending on $T$, $K$ and on the constants related to $f,g,c,b,\sigma$) such that
	 \begin{align*}
	|\overline{v}_i^h(t_k,x)-\overline{v}_i^h(t_k,x')| \le C(1 +|x|+|x'|)|x-x'|,
	 \end{align*}
	 for all $(x,\; x') \in (\rset^d)^2$, for all $k=0,\cdots,N$, for all $i \in A$.
\end{prop}

\begin{proof} We introduce 
	\begin{align*}
		\overline{J}^h(t_k,x,\alpha):=\e \left( \sum_{q =k}^{N-1} f(t_{q},\overline{X}^{h, t_k,x,\alpha}_{t_{q}},\alpha_{t_{q}})h + g(\overline{X}^{h,t_k,x,\alpha}_{t_N},\alpha_{t_N})-\sum_{n=1}^{N_T(\alpha)} c(\eta_n, \overline{X}^{h, t_k,x,\alpha}_{\eta_n}, \beta_{n-1},\beta_n)\right).
	\end{align*}
Then we have, using Remark \ref{rem1}, $\overline{v}_i^h(t_k,x)=\sup_{\alpha \in \m A^{K,h}_{t_k,i}} \overline{J}^h(t_k,x,\alpha)=\overline{J}^h(t_k,x,\alpha^\star)$, where $\alpha^\star$ denotes the optimal control (in the case of discretized problems, the existence of optimal controls is granted). We also denote $\alpha'^\star$ the optimal control associated to the starting point $x'$ : $\overline{v}_i^h(t_k,x')=\overline{J}^h(t_k,x',\alpha'^\star)$. We have
\begin{align*}
	\overline{v}_i^h(t_k,x)-\overline{v}_i^h(t_k,x')&=\overline{J}^h(t_k,x, \alpha^\star)-\overline{J}^h(t_k,x',\alpha'^\star)\\
	& =\overline{J}^h(t_k,x,\alpha^\star)-\overline{J}^h(t_k,x',\alpha^\star)+\underbrace{\overline{J}^h(t_k,x',\alpha^\star)-\overline{J}^h(t_k,x',\alpha'^\star)}_{ \le 0}\\
	& \le \overline{J}^h(t_k,x,\alpha^\star)-\overline{J}^h(t_k,x',\alpha^\star)\\
	& =\e \left(h\sum_{l=k}^{N-1}\left(f(t_l,\overline{X}_{t_l}^{h, t_k,x,\alpha^\star},\alpha^\star_{t_l})-f(t_l,\overline{X}_{t_l}^{h,t_k,x',\alpha^\star},\alpha^\star_{t_l})\right)\right)\\
	&\;\;\;+\e\left(g(\overline{X}_{t_N}^{h, t_k,x,\alpha^\star},\alpha^\star_{t_{N-1}})-g(\overline{X}_{t_N}^{h, t_k,x',\alpha^\star},\alpha^\star_{t_{N-1}})\right)\\
	&\;\;\;-\e\left(\sum_{n=1}^{N_T(\alpha^\star)} c(\eta_n^\star,\overline{X}_{\eta_n^\star}^{h,t_k,x,\alpha^\star}\beta_{n-1}^\star,\beta_n^\star)-c(\eta_n^\star,\overline{X}_{\eta_n^\star}^{h,t_k,x',\alpha^\star}\beta_{n-1}^\star,\beta_n^\star)\right)\\
	&\le T L_f \sup_{k\le l \le N-1} \e |\overline{X}_{t_l}^{h, t_k,x,\alpha^\star}-\overline{X}_{t_l}^{h, t_k,x',\alpha^\star}|+L_g \e |\overline{X}_{t_N}^{h, t_k,x,\alpha^\star}-\overline{X}_{t_N}^{h, t_k,x',\alpha^\star}|\\
	&\;\;\;+ L_c \|N_T(\alpha^\star)\|_2 \sup_{k\le l \le N-1}(\e |\overline{X}_{t_l}^{h, t_k,x,\alpha^\star}-\overline{X}_{t_l}^{h, t_k,x',\alpha^\star}|^2)^{1/2}\\
	&\le (TL_f +L_g + L_c \sqrt{K} (1+|x|)) \sup_{k\le l \le N}(\e |\overline{X}_{t_l}^{h, t_k,x,\alpha^\star}-\overline{X}_{t_l}^{h, t_k,x',\alpha^\star}|^2)^{1/2}.
\end{align*}
The inequality obtained in the third line results from the optimality of $ \alpha^{\star'}$ for optimal control problem with starting point $x'$.
Since we have $\e |\overline{X}_{t_l}^{h, t_k,x,\alpha^\star}-\overline{X}_{t_l}^{h,t_k,x',\alpha^\star}|^2\le C|x-x'|^2$, we get that $\overline{v}_i^h(t_k,x)-\overline{v}_i^h(t_k,x')\le C(1+|x|)|x-x'|$. Symmetrically we have\\ $\overline{v}_i^h(t_k,x')-\overline{v}_i^h(t_k,x)\le C(1+|x'|)|x-x'|$, then we get the result.
\end{proof}

\begin{thm}{\cite[Theorem 3.2]{GKP12}}\label{thm:erreur_vih_vbarreih}
	Under Assumptions \ref{hyp:b_sigma} and \ref{hyp:f-g-cout}, there exists a positive constant $C$ (not depending on $h$) such that
	\begin{align*}
		|v_i^h(t_k,x)-\overline{v}_i^h(t_k,x)|\le C(1+|x|^2)\sqrt{h},
	\end{align*}
	for all $(t_k,x,i) \in \mathbb{T}_h \times \rset^d \times A$. 
\end{thm}

\begin{prop}{\cite[Section 4, equations (4.1) and (4.2)]{GKP12}}\label{prop:DPE_vbarre_i_h}
	$\overline{v}_i^h$ solves the following dynamic programming equation
	\begin{align}\label{eq-dpe}
		\left\{ \begin{array}{l}
			\overline{v}_i^h(t_N,x)=g(x,i),\\
			\overline{v}_i^h(t_k,x)=\max_{j \in A} \{\e (\overline{v}_j^h (t_{k+1},\overline{X}^{h, t_k,x,j}_{t_{k+1}}))+f(t_k,x,j)h-c(t_k,x,i,j)\}
		\end{array}
		\right.
	\end{align}
	for $k=N-1,\cdots,0$, $(i,x) \in A \times \rset^d$, where $\overline{X}^{h,t_k,x,i}$ is the solution to the Euler scheme
	\begin{equation}\label{euler_scheme}
		\overline{X}^{h, t_k,x,i}_{t_{k+1}}=F_i^h(t_k,x,G_{k+1}):=x+b(t_k,x,i)h+\sigma(t_k,x,i)\sqrt{h}G_{k+1}.
	\end{equation}
\end{prop}

\begin{prop}\label{prop:lip_vbarre_ih_i} Under Assumption \ref{hyp:f-g-cout-i}, the function $i \longmapsto \overline{v}_i^h(t_k,x)$ is Lipschitz in $i$, i.e. 
	 \begin{align*}
	|\overline{v}_i^h(t_k,x)-\overline{v}_j^h(t_k,x)| \le L_0|i-j|
	 \end{align*}
	 for all $k=0,\cdots,N$, for all $(i,j) \in A$, for all $x \in \rset^d$.
\end{prop}

\begin{proof}
	By using \eqref{eq-dpe}, for $k=N$ we have $\overline{v}_i^h(t_N,x)=g(x,i)$. Since $g$ satisfies Assumption \ref{hyp:f-g-cout-i} we get the result. For $k <N$, Equation \eqref{eq-dpe} gives
	\begin{align*}
		\overline{v}_i^h(t_k,x)-\overline{v}_j^h(t_k,x)=&\max_{q \in A} \{\e (\overline{v}_{q}^h (t_{k+1},\overline{X}^{h, t_k,x,q}_{t_{k+1}}))+f(t_k,x,q)h-c(t_k,x,i,q)\}\\
		&-\max_{q \in A} \{\e (\overline{v}_{q}^h (t_{k+1},\overline{X}^{h, t_k,x,q}_{t_{k+1}}))+f(t_k,x,q)h-c(t_k,x,j,q)\}.
	\end{align*} 
Then 
\begin{align*}
		|\overline{v}_i^h(t_k,x)-\overline{v}_j^h(t_k,x)|\le  \max_{q \in A} \{|c(t_k,x,i,q)-c(t_k,x,j,q)|\}
\end{align*}
and the result follows from Assumption \ref{hyp:f-g-cout-i}.
\end{proof}

\subsection{Space Localization}\label{sec:space_loc}

In the following we consider the killed process associated to $\ov{X}^{h,t_k,x,\alpha}$ defined in (\ref{euler_scheme}). Let $D=[-R,R]^d$ a convex set of $\rset^d$ which contains $x$. For each $j \in \{1,\cdots,d\}$, we define the stopping time $\tau_j$ and the killed process $\ov{X}^{j,D,h,t_k,x,\alpha}:=(\ov{X}^{j,D,h,t_k,x,\alpha}_t)_{0\le t \le T}$ as follows :
\begin{align*}
	\tau_j=\inf\{t \in [0,T] \;: \; \ov{X}^{j,h,t_k,x,\alpha}_{t} \notin [-R,R]\}\\
	\ov{X}^{j,D,h,t_k,x,\alpha}_{t}=\ov{X}^{j,h,t_k,x,\alpha}_{t \wedge \tau_j},\; t\in [0,T].
\end{align*}
In other words $\ov{X}^{D,h,t_k,x,\alpha}:=(\ov{X}^{j,D,h,t_k,x,\alpha}_s)^{1\le j \le d}_{t_k \le s \le T}$ is equal to $\ov{X}$ most of the time (i.e. when $\ov{X}^{h,t_k,x,\alpha}_{t_q} \in D$), except when one component of $\ov{X}^{h,t_k,x,\alpha}_{s}$ goes outside $D$. In such a case the corresponding component of $\ov{X}^{D,h,t_k,x,\alpha}_{t_q}$ is killed and remains on the border of the domain $D$ whereas the others components are unaffected. The killed process $\ov{X}^{D,h,t_k,x,\alpha}$ is bounded and Markovian. \\
One can choose $R$ sufficiently large such that 
\begin{align*}
	\sup_{s \in [t_k,T]}\|\ov{X}^{h,t_k,x,\alpha}_{s}-\ov{X}^{D,h,t_k,x,\alpha}_{s}\|_4\le \varepsilon
\end{align*}
for some $\varepsilon >0$. In this case, we set $R=R(T,\varepsilon)$. This is the parameterization of the domain $D=D_{\varepsilon}$ we adopt in the following.\\

\noindent We define $\ov{v}^{D,h}_i$ as the value function $\ov{v}^{h}_i$ in the proof of Proposition \ref{prop:local_lip_vbarre_ih}, i.e. 

\begin{align}\label{eq:v_barre_i_dh}
	\overline{v}_i^{D,h}(t_k,x)=\sup_{\alpha \in \m A^{K,h}_{t_k,i}} \overline{J}^{D,h}(t_k,x,\alpha)
\end{align}
where 
\begin{align*}
		\overline{J}^{D,h}(t_k,x,\alpha):=\e \left( \sum_{q =k}^{N-1} f(t_{q},\overline{X}^{D,h,t_k,x,\alpha}_{t_{q}},\alpha_{t_{q}})h + g(\overline{X}^{D,h,t_k,x,\alpha}_{t_N},\alpha_{t_N})-\sum_{n=1}^{N_T(\alpha)} c(\eta_n, \overline{X}^{D,h,t_k,x,\alpha}_{\eta_n}, \beta_{n-1},\beta_n)\right).
\end{align*}

\begin{prop}\label{prop:error_between_v_barre_and_v_barre_D}
Let assume Assumptions \ref{hyp:b_sigma} and \ref{hyp:f-g-cout}. There exists a constant $C>0$ depending on $f,g,c,T$ and $K$ (introduced in Remark \ref{rem1}) such that for all $\varepsilon >0$ and for all $(x,i)\in \rset^d \times A$ :
		\begin{align*}
			|\ov{v}^h_i(t,x)-\ov{v}^{D,h}_i(t,x)|\le C (1+|x|)\varepsilon.
		\end{align*}
\end{prop}

\begin{proof}
	We have $\overline{v}_i^{h}(t_k,x)=\overline{J}^{h}(t_k,x,\alpha^{\star})$ and $\overline{v}_i^{D,h}(t_k,x)=\overline{J}^{D,h}(t_k,x,\alpha^{D,\star})$.\\
	We have
\begin{align*}
	\overline{v}_i^h(t_k,x)-\overline{v}_i^{D,h}(t_k,x)&=\overline{J}^h(t_k,x,\alpha^\star)-\overline{J}^{D,h}(t_k,x,\alpha^{D,\star})\\
	& =\overline{J}^h(t_k,x,\alpha^\star)-\overline{J}^{D,h}(t_k,x,\alpha^\star)+\underbrace{\overline{J}^{D,h}(t_k,x,\alpha^\star)-\overline{J}^{D,h}(t_k,x,\alpha^{D,\star})}_{ \le 0}\\
	& \le \overline{J}^h(t_k,x,\alpha^\star)-\overline{J}^{D,h}(t_k,x,\alpha^\star)\\
	& =\e \left(h\sum_{l=k}^{N-1}\left(f(t_l,\overline{X}_{t_l}^{h,t_k,x,\alpha^\star},\alpha^\star_{t_l})-f(t_l,\overline{X}_{t_l}^{D,h,t_k,x,\alpha^\star},\alpha^\star_{t_l})\right)\right)\\
	&\;\;\;+\e\left(g(\overline{X}_{t_N}^{h,t_k,x,\alpha^\star},\alpha^\star_{t_{N-1}})-g(\overline{X}_{t_N}^{D,h,t_k,x,\alpha^\star},\alpha^\star_{t_{N-1}})\right)\\
	&\;\;\;-\e\left(\sum_{n=1}^{N_T(\alpha^\star)} c(\eta_n^\star,\overline{X}_{\eta_n^\star}^{h,t_k,x,\alpha^\star}\beta_{n-1}^\star,\beta_n^\star)-c(\eta_n^\star,\overline{X}_{\eta_n^\star}^{D,h,t_k,x,\alpha^\star}\beta_{n-1}^\star,\beta_n^\star)\right)\\
	&\le T L_f \sup_{k\le l \le N-1} \e |\overline{X}_{t_l}^{h,t_k,x,\alpha^\star}-\overline{X}_{t_l}^{D,h,t_k,x,\alpha^\star}|+L_g \e |\overline{X}_{t_N}^{h,t_k,x,\alpha^\star}-\overline{X}_{t_N}^{D,h,t_k,x,\alpha^\star}|\\
	&\;\;\;+ L_c \|N_T(\alpha^\star)\|_2 \sup_{k\le l \le N-1}(\e |\overline{X}_{t_l}^{h,t_k,x,\alpha^\star}-\overline{X}_{t_l}^{D,h,t_k,x,\alpha^\star}|^2)^{1/2}\\
	&\le (TL_f +L_g + L_c \sqrt{K} (1+|x|)) \sup_{k\le l \le N}(\e |\overline{X}_{t_l}^{h,t_k,x,\alpha^\star}-\overline{X}_{t_l}^{D,h,t_k,x,\alpha^\star}|^2)^{1/2}.
\end{align*}
\end{proof}

The following proposition is equivalent to Proposition \ref{prop:DPE_vbarre_i_h} when $\ov{X}$ is replaced by $\ov{X}^D$ 
\begin{prop}\label{prop:DPE_vbarre_i_Dh}
	$\overline{v}_i^{D,h}$ defined by \eqref{eq:v_barre_i_dh} solves the following dynamic programming equation
	\begin{align}\label{eq-dpe-D}
		\left\{ \begin{array}{l}
			\overline{v}_i^{D,h}(t_N,x)=g(x,i),\\
			\overline{v}_i^{D,h}(t_k,x)=\max_{j \in A} \{\e (\overline{v}_j^{D,h} (t_{k+1},\overline{X}^{D,h,t_k,x,j}_{t_{k+1}}))+f(t_k,x,j)h-c(t_k,x,i,j)\}
		\end{array}
		\right.
	\end{align}
	for $k=N-1,\cdots,0$, $(i,x) \in A \times \rset^d$, where $\overline{X}^{D,h,t_k,x,i}$ is the killed version of $\overline{X}^{h,t_k,x,i}$.
\end{prop}

\section{The randomized control problem and associate BSDE}\label{sec:randomization}
For sake of completeness, we provide a brief description of the \textit{randomization} method and we introduce the associate randomized BSDE. For all technical details and proofs, the interested reader is referred either to \cite{BCFP_18} or to \cite{FM20}. We also mention the recent monograph \cite{Fuhrman25} which provides an overall overview of the \textit{randomization} method (without detailing proofs) and list the main applications and recent developments in this field. \\
\noindent In the context of optimal switching problems and relaxing the assumption of finiteness of the set of modes, the authors in \cite{FM20} extend successfully the \textit{randomization} method employed in \cite{BCFP_18} by proving that the randomized value functional coincides with the primal one. In addition, an explicit characterization in terms of the minimal solution of a randomized BSDE (more precisely, a BSDE with constrained jumps) is provided which is the one we are interested in solving numerically. \\
For clarity, we describe the randomized control problem and its value functional. To sum up, the two main interests of this methodology are the following ones
\begin{itemize}
 \item the two value functionals $ v_i$ and $v_i^{\m R} $ (defined below in (\ref{eq:viR}) and corresponding to the value of the original optimal switching problem (resp. of the randomized (or dual) control problem)) coincide.
 \item the randomized value functional admits a BSDE representation and, under Assumptions \ref{hyp:b_sigma}, \ref{hyp:f-g-cout} and \ref{hyp:f-g-cout-i}, we obtain a representation of Feynman-Kac type. 
\end{itemize}

Relying on those theoretical results, our main motivation is to provide, analyze a fully implementable numerical scheme for this BSDE and provide an explicit error. These achievements/contributions are stated and proved in Section 5. 

\subsection{Presentation of randomized control problem}
Hereafter, we provide a standard construction of the randomized set-up.
Starting from the complete probability space $(\Omega, \mathbb{F}, \mathbb{P})$ where lives a $\mathbb{F}$-adapted Brownian motion $W$, let consider
($\Omega^{'}, \mathbb{F}^{'}, \mathbb{P}^{'} $) another probability space. On $ \Omega^{'}$ lives a Poisson random measure $\mu$ with finite intensity measure $\Lambda$ on $A := \{1, \cdots, m\}$ ($A$  standing here for the finite set of modes) and having full support on $A$ (i.e. $\Lambda(\{a\}) > 0$ for any $a$ in $A$).\\
By definition of the intensity measure $\Lambda$, such a Poisson random measure $\mu$ admits $ \hat{\mu}(ds,da) = \Lambda(da)ds$ as compensating measure meaning that
 $\tilde{\mu}(ds,da) = \mu(ds,da) - \Lambda(da)ds, $ is a martingale random measure. We introduce this martingale measure $\tilde{\mu} $ since we want to distinguish the finite part and the martingale part of the \textit{randomized} BSDE. \\
It is also known $ \mu(\omega^{'}, dt,da) := \sum_{m } \delta_{\tau_m, \xi_m}(dt,da)$ is a counting measure on $[0;+\infty [ \times A$, where $(\xi_m)_{m \ge 1}$ is a sequence of $A$-valued random variables and $(\tau_m)_{m \ge 1}$ is a nondecreasing sequence of r.v. with values in $(0,\infty)$.
To this Poisson random measure $\mu$, we also associate the (Poisson) point process $I$ satisfying
\begin{align}
	I_t=I_0\ind_{[0,\tau_1)}(t)+\sum_{m \ge 1}\xi_m \ind_{[\tau_m,\tau_{m+1})}(t)\ind_{\tau_{m+1} \le T} ,\;\;  0\le t\le T.
\end{align}
 We now define the enlarged probability space $(\ov{\Omega}, \mathbb{G}, \ov{\mathbb{P}})$ by setting
 $$\displaystyle{\ov{\Omega} = \Omega \times \Omega^{'} \;\; \mathbb{G} = \mathbb{F}^{W} \vee \mathbb{F}^{\mu} \vee \mathcal{N} \;\mathrm{and} \; \ov{\mathbb{P}} = \mathbb{P} \otimes \mathbb{P}^{'}}. $$
We now introduce $\ov{W}$ and $\ov{I}$ which are the canonical extensions of $W$ and $I$ defined as follows: $\ov{W}_t(\omega, \omega^{'}) = W_t(\omega)$ and $\ov{I}_t(\omega,  \omega^{'})=I_t( \omega^{'})$. By construction, $\ov{W}$ is again a $\ov{\mathbb{F}}$-adapted Brownian motion and $\ov{I}$ is a Poisson point process independent of $\ov{W}$ (with random measure $\ov{\mu}$ having the same intensity $\Lambda$).
With a slight abuse of notations and for clarity, we shall again write $ W$, $I$ and $\mu$ instead of $\ov{W}$, $\ov{I}$ and $\ov{\mu}$.

Let introduce the randomized control problem: for this, let define the set $\m A^{\m R} $ of admissible controls as follows
$$\displaystyle{ \m A^{\m R} := \{ \nu: [0,T] \times \ov{\Omega } \times A \mapsto  ]0; _;+\infty[,
\;\m P_{\mathbb{G}}  \otimes \mathcal{B}(A) \;\ \textrm{meas.}\; \textrm{and} \;\textrm{essentially bounded}. \}. }$$
To any $\nu$ in $ \m A^{\m R}  $, one associates the equivalent probability measure $\mathbb{P}^{\nu} $ which has the following (Radon-Nikodym density)
$$  \displaystyle{\frac{d\mathbb{P}^{\nu} }{d  \ov{\mathbb{P}} }_{ \Big|\ov{\mathbb{F}_T}} =
\m E_T( (\nu -1) \cdot \mu) := \exp \left( -\int_{0}^{T} \int_A (\nu_s(a)-1) \lambda(da)ds \right) \prod_{m,\; \tau_m \le T} \nu_{ \tau_m} (\xi_m)}. $$

Finally, let define the pair ($I,X$) of forward $\mathbb{G}$-adapted processes with $I$ taking values in $A$ and $X$ taking values in $\mathbb{R}^d$. Assuming that ($I, X$) starts from ($i,x$) at time $0$, it satisfies
\begin{align}\label{eq:dynamique_XI}
	\left\{\begin{array}{l}
\displaystyle{I_t=i +\int_{(0,t]}\int_A (a-I_{s^-})\mu(ds,da),}\\
\displaystyle{X_t= x+\int_0^t b(s, X_s,I_s)ds +\int_0^t \sigma(s,X_s,I_s) dW_s}\\
	\end{array}
	\right.
\end{align}
For any given $i$ in $A$, the deterministic value functional $v_i^{\m R}(0,x) $ is such that
\begin{equation}\label{eq:viR}
v^{\m R}_i(0,x)  = \sup_{ \nu \in  \m A^{\m R}  }  J_0^{\m R} (\nu)
\end{equation}
with its reward functional $J_0^{\m R} (\nu)$ defined by
\begin{equation}\label{eq:randomizedfunc}
\displaystyle{ J_0^{\m R} (\nu)  = \mathbb{E}^{\nu} \left(g(X_T,I_T) +\int_{0}^T f(X_s,I_s) ds - \sum_{m, \; \tau_m \le T} c(\tau_m,X_{\tau_m}, \xi_{m-1}, \xi_{m}) \right)  },
\end{equation}
where $ \mathbb{E}^{\nu}$ denotes the expectation under $\mathbb{P}^{\nu} $.
\begin{rem}
$ \\ $
\begin{itemize}
 \item[(i)]  Contrary to the case of the primal control problem, the pair of forward processes ($I,X$) associated to the randomized one is now uncontrolled. 
  \item[(ii)] Concerning numerical simulations and if $\nu \equiv 1 $ then $ \mathbb{P}^{\nu} =  \ov{\mathbb{P}}$ and one can simulate (exactly in law) discrete time trajectories of $I$ since it is a Poisson point process with given intensity $\Lambda$. Once a given trajectory of $I$ is simulated (on a fixed discrete time grid), one can simulate a discretized version of $X^I$ in \eqref{eq:dynamique_XI} by using the Euler-Maruyama scheme.
 
 \item[(iii)]
  In the dual control problem defined by (\ref{eq:viR})-(\ref{eq:randomizedfunc}), the effect of choosing $\mathbb{P}^{\nu} $ as a new probability measure has for effect to modify the intensity of the Poisson random measure (thanks to Girsanov's theorem for Poisson processes, the new intensity measure is explicitly defined by $\Lambda^{\nu}(da) =  \nu_s(a) \Lambda(da)$). 

\end{itemize}

\end{rem}
\noindent Similarly and for any given $e: =(t,x,i)$ in $ [0,T] \times \rset^d \times A$, we now define the dynamical extension of \eqref{eq:dynamique_XI}-\eqref{eq:viR} and \eqref{eq:randomizedfunc}: for all $s$, $s \in [t,T]$, 
 \begin{align}\label{eq:dynamique_XI_2}
	\left\{\begin{array}{l}	    
	\displaystyle{    I^e_s =i +\int_{t}^s \int_A (a-I^e_{r^-})\mu(dr,da)},\\
	\displaystyle{X^{e}_s= x+\int_t^s b(X^{e}_r,I^e_r)dr +\int_t^s \sigma(X^{e}_r,I^e_r) dW_r}	
	\end{array}	\right.
 \end{align}
 For any given $i$ in $A$, the deterministic value functional $v_i^{\m R}(t,x) $ is such that
\begin{equation}\label{eq:dynamic_viR}
v^{\m R}_i(t,x)  = \sup_{ \nu \in  \m A^{\m R}  }  J_t^{\m R} (\nu)
\end{equation}
with its reward functional $J_t^{\m R} (\nu)$ defined by
\begin{equation}\label{eq:dynamic_randomizedfunc}
\displaystyle{ J_t^{\m R} (\nu)  = \mathbb{E}^{\nu} \left(g(X_T^{e},I^e_T) +\int_{t}^T f(X_s^{e},I^e_s) ds - \sum_{m,\;t \le \tau_m \le T} c(\tau_m,X_{\tau_m}^{e}, \xi_{m-1}, \xi_{m}) \right)  }.
\end{equation}

\subsection{Relationship with the solution of a BSDE with jump constraints}
 We now introduce the nonlinear jump-constrained BSDE we are interested 
 in solving numerically. For this, let fix $ e :=(t,x,i)$ in $ [0,T ] \times \rset^d \times A $ and let consider the pair ($I^e, X^{e}$) defined as the forward Markov regime-switching diffusion process solving system (\ref{eq:dynamique_XI_2}). \\
\noindent  We say that a quadruple $(Y^e,Z^e,U^e,K^e)$ of processes is a solution of a jump constrained BSDE with driver $f$, terminal condition $g$ and constraint $h$
  if it is in $\m S^2_{\mb G}\times L^2_{\mb G}(W)\times L^2(\mu)\times A^2_{\mb G}$ and if it satisfies
\begin{align}\label{eq:BSDE}
	\left\{\begin{array}{l}
		Y^e_s=g(X^{e}_T,I^e_T)+\int_s^T f(r,X^{e}_r,I^e_r) dr +K^e_T-K^e_s -\int_s^T Z^e_r dW_r -\int_s^T \int_A U^e_r(a)\tilde{\mu}(dr,da),\; t \le s \le T\\
		U^e_s(a) \le c(s,X^{e}_s,I^e_{s^-},a)\;\; d\p \otimes ds \otimes \lambda(da) \mbox{ a.e. on } \Omega \times [t,T] \times A.
	\end{array}
	\right.    
\end{align}
where the jump constraint condition is $h(s, U^e_s(a)) := U^e_s(a)- c(s,X^{e}_s,I^e_{s^-},a) \le 0 $. It has to  be satisfied $d\p \otimes ds \otimes \lambda(da)$-almost everywhere. \\
\noindent $(Y^e,Z^e,U^e,K^e)$ is called as a minimal solution of (\ref{eq:BSDE}) if, for any other quadruple $ (Y^{e,1},Z^{e,1},U^{e,1},K^{e,1})$ in $ \m S^2_{\mb G}\times L^2_{\mb G}(W)\times L^2(\mu)\times A^2_{\mb G}$ satisfying both the first equation in (\ref{eq:BSDE}) and the jump constraint, it holds that $ Y_s^e \le Y_s^{e,1}$-$\mathbb{P}$-a.s. for all $s$ in $[t, T]$.
 \\
  Due to standard Assumption \ref{hyp:b_sigma}, the pair $(I^e, X^{e})$ of processes valued in $A \times \rset^d $ is the unique (up to indistinguishability) solution of (\ref{eq:dynamique_XI_2}).

\begin{rem}
 Due to the last condition on the jump component $U^e$ in (\ref{eq:BSDE}), such a BSDE is not a standard one. Similar BSDEs have been studied originally in \cite{KMPZ_10}, or more recently and under more general assumptions in \cite{EK_14a} or in \cite{KLP_15}.\\
In particular, in \cite[Theorem 2.1]{EK_14a}, sufficient conditions ensuring existence of a minimal solution $(Y^e,Z^e,U^e,K^e)$ are given, the minimal solution being obtained as the non decreasing limit of a penalized scheme. In our present set-up, all required conditions are fulfilled.   
 \end{rem}


\indent For sake of completeness, we provide and state below some results which link the (minimal) solution to the randomized BSDE with the stochastic OSP described in Section 2.
 These results are not new except the proof of the continuity property (w.r.t ($t,x$)) of each $v_i$ which we do not find explicitely under our hypotheses. For clarity, we provide below a brief proof relying on some results of two papers.\\
The following result is the central motivation to implement and
analyze theoretically numerical schemes for the minimal solution of BSDE (\ref{eq:BSDE}).
\begin{prop}\label{randomized-BSDErep}
$ \\ $
\begin{enumerate}
	\item[(i)] Referring to Theorems 3.2 and 3.3, \cite{EK_14b} (or, in a more general case, Remark 5.1 in \cite{FM20}), the initial value
	$Y_0^{0,x,i}$ of BSDE (\ref{eq:BSDE}) satisfies $$Y_0^{0,x,i} = v_i^{\m R}(0,x) =v_i(0,x) \quad (\textrm{with} \;v_i(0,x) = \sup_{\alpha \in \m A_i} J_0(\alpha)),$$
which exactly means that the primal value functional $ v_i(0, \cdot)$ and the dual one $ v_i^{\m R}(0, \cdot)$ coincide.
	\item[(ii)] For each $i$, $(t,x ) \mapsto Y_t^{t,x,i} := v_i(t,x)$ is deterministic. \\
 and the family $ ((t,x) \mapsto v_i(t,x))_{i=1}^m$ provides a viscosity solution of system (\ref{eq2bis}) :
	\begin{align}\label{eq2bis}
	&\min \{-\frac{\partial v_i}{\partial t}-b(x,i)\cdot D_x v_i-\frac{1}{2}\mbox{tr}(\sigma(x,i)\sigma(x,i)'D_x^2 v_i)-f(x,i),v_i-\max_{j \neq i}(v_j-c(t,x,i,j))\}=0 \notag\\
	& \hfill \mbox{on }[0,T)\times \rset^d.
\end{align}
	\item[(iii)]  Combining Theorem 2.1 (and Remark 2.1) in \cite{EK_10} 
	 and Theorems 4.1 (and corollary 4.1) in \cite{BCP14}, $(t,x) \mapsto v_i(t,x)$ is continuous for each $i$. In addition, 
it holds that \begin{equation}\label{eq:FeynmanKac_eq}
	\forall \; s\in [t,T], \quad \quad Y_s^e=v_{I_s}(s,X_s^{e}).  
	 \end{equation}
	 The process $Y^e$ is quasi-left continuous (in time) implying that it cannot have predictable jumps and the jump component $U^e$ satisfies
	 $$  U_s^e(a) = v_{a}(s, X_s^e) - v_{I_{ s-}}(s, X_s^e), \;\; \lambda(da) ds\; d\mathbb{P} -a.e. $$
\end{enumerate}
\end{prop}
\noindent For later use we introduce below the so-called \textit{no-loop} property\\
\begin{align}\label{Noloop-prop}
 \nonumber \forall \; N \ge 3,\; \forall \; (i_1, \cdots, i_N) \in A, \quad \textrm{such that} \; i_{j} \neq i_{j+1} \; \textrm{and}\; i_N=i_1 \\
 \sum_{j =1}^{N-1} c(t,x, i_j, i_{j+1}) > 0 \quad  \quad \textrm{whatever} \; (t,x) \in [0,T] \times \rset^d.
\end{align}

\begin{rem}
$ \\ $
\noindent (a) Previous property (\ref{Noloop-prop}) intuitively means that implementing a strategy with an instantaneous circle of switchings (starting from $i_1$ and such that $i_N =i_1$ after $N$ changes of regimes) has a strictly positive cost. Such a strategy induces a smaller profit and is therefore not optimal. \\
\noindent (b) Our assumptions \ref{hyp:f-g-cout} (point 4 and 5) on the cost functionals implies the (weaker) no-loop property. The inductive proof (on the length of the instantaneous circle of switchings) is straightforward and thus omitted.\\  
  \noindent (c) We cannot rely on the results for system (\ref{eq2}) stated in \cite{EK_14a} their assumptions being strictly stronger (both $f$ and $g$ are bounded). \\
We rather quote \cite{BCP14} which studies a robust switching control problem. The associate system of Quasi Variationnal Inequalities (QVI in short) is therefore more general. Up to our knowledge, this is the more general paper where both existence and uniqueness of a viscosity solution \footnote{This solution lies in the class of deterministic functions with at most polynomial growth.} are proved in the case of a controlled diffusion process. The methodology in \cite{BCP14} is similar as in \cite{HM_13} except that, in the latter, the diffusion is uncontrolled (even if both $f$ and $g$ may be more general).\\
  \end{rem}
  
For completeness, we now provide below a sketch of the proof of the continuity property (point (ii), Proposition \ref{randomized-BSDErep}). 
\begin{proof} 
Referring to results stated in Section 2 (essentially based on those of \cite{GKP12}) and relying on Theorem 3.1 in \cite{BCP14}, we claim that $((t,x) \mapsto v_i(t,x))_i$, with $(v_i(t,x))_i$ standing for the value functional associated with our OSP, is a (possibly discontinuous) viscosity solution of (\ref{eq2}). Combining point (b) in our previous remark, which gives the "no-loop" property in our case, with Theorem 4.1 in \cite{BCP14}, system (\ref{eq2}) satisfies a comparison result (in the context of viscosity solution). As a by product we obtain both uniqueness and continuity of $((t,x) \mapsto v_i(t,x))_i$. Existence is obtained by the stochastic Perron's method which gives both a (upper semicontinuous) subsolution $( \overline{v}_i)$ and a (lower semicontinuous) supersolution $ (\underline{v}_i)$. 	From the comparison result, it yields that $\overline{v}_i \le \underline{v}_i $ for all $i$ from which we deduce the equality (since $ \underline{v}_i \le \overline{v}_i$ is clear by construction).

\end{proof}

\section{Numerical scheme based on dynamic programming equation}\label{sec:numerical_scheme}
We follow and adapt to our optimal switching problem the scheme proposed in \cite{KLP_14} and in \cite{KLP_15}. We study its convergence by applying the results of Section \ref{sec:OSP} and by extending the results obtained in \cite{ACLP14} in the case of an uncontrolled state process. The main theorem of this Section is Theorem \ref{main_thm}. It gives the $L^2$-error of convergence between $Y$, the solution of the randomized BSDE \eqref{eq:BSDE}, and its approximation $\tilde{Y}^D$, described in \eqref{E4}. This error involves the time step discretization, the space localization, the local regression parameter and the number of Monte-Carlo simulations.\\

\noindent Throughout the sequel, we consider a regular grid $\mathbb{T} $ of $[0,T]$ with $N+1$ time points $(t_0,\cdots,t_N)$ where $t_k=k\frac{T}{N}:=kh$ and fix $ e =(0, x_0, i) $ in $ [0,T]  \times \rset^d \times A$ such that $I_0= \xi_0=i$.

\subsection{Discretization of $(I^e, X^e)$}

We first study the discrete time approximation of the pair ($I^e,\;X^e$) of forward processes. Denoting $(\tau_m,\xi_m)_n$ the jump times and marks associated to $\mu$, $I^e$ is explicitely written as
\begin{align}\label{eq-I}
	I^e_s=\xi_0\ind_{0\le s < \tau_0}+\sum_{m\ge 1} \xi_m \ind_{\tau_{m} \le s < \tau_{m+1}},\;\; 0 \le s \le T.
\end{align}	 
 Throughout the remaining part of the paper and to avoid cumbersome notations, we drop the symbol $e$ both for $I^e$ and for the various approximations of $X^e$: 
 we now discretize $ X^e$ by using the following standard Euler scheme
\begin{align}\label{eq:eulerapprox_controlled_diff}
	\left\{ \begin{array}{l}
		\ov{X}_{0}=x_0, \\
		\mbox{ and for all } s \in ]t_{k-1},t_{k}], \mbox{ for all } k \in \{1,\cdots,N\}:\\
\ov{X}_{s}=\ov{X}_{t_{k-1}}+(s-t_{k-1})b(t_{k-1},\ov{X}_{t_{k-1}},I_{t_{k-1}})+\sigma(t_{k-1},\ov{X}_{t_{k-1}},I_{t_{k-1}})(W_s-W_{t_{k-1}}).
	\end{array}\right. 
\end{align}
$(\ov{X}_s)_s$ is a continuous process such that $ \ov{X}_0 =x_0$ and $\ov{X}_{t_k}$ is $\m F^W_{t_k}\vee \m F^{\mu}_{t_{k-1}}$ measurable.\\

\subsection{Space localization}

We proceed as in Section \ref{sec:space_loc} by introducing the (killed) process $ \ov{X}^D$ associated to $\ov{X}$. Similarly, we introduce the set $D = [-R, R]^d$ where $R$ is fixed (large enough) so that 
\begin{align}\label{eq: error_killed_X}
	\sup_{t\in [0,T]}\|\ov{X}_t-\ov{X}^D_t\|_4 \le \varepsilon
\end{align}
for some given $\varepsilon >0$. Such a property (\ref{eq: error_killed_X}) results from the estimates obtained in Lemma \ref{lem1}. We note that $R=R(T,\varepsilon)$ and, for sake of clarity, we again denote $D$ (instead of $D_{\varepsilon}$). 

\subsection{Discretization of the jump-constrained BSDE}
Once the two discrete time processes $ I$ and $ \ov{X}$ are
 simulated on the grid, one can write the following discretized backward scheme of the jump-constrained BSDE \eqref{eq:BSDE} (such a scheme is inspired by the one given in \cite{KLP_14} but it is adapted to our specific contraint condition).

\begin{align}\label{E1}
	\left\{\begin{array}{l}
		\overline{Y}_{t_N}=\m Y_{t_N}=g(\overline{X}^{\theta_{t_{N-1}}}_{t_N},I_{t_{N-1}}),\\
		\mbox{ and for all } k \in \{N-1,\cdots,0\}\\	
		\m Y_{t_{k}}( j)
		=\e(\overline{Y}_{t_{k+1}}|\overline{X}^{\theta_{t_{k-1}}}_{t_{k}},I_{t_{k}}=j )+hf(t_{k},\overline{X}^{\theta_{t_{k-1}}}_{t_k},j)\\
		\overline{Y}_{t_k}=\max_{j \in A} \{\m Y_{t_k}(j) -c(t_k,\overline{X}^{\theta_{t_{k-1}}}_{t_k},I_{t_{k-1}},j)\}
	\end{array}\right.
\end{align}
where $\theta_{t_{k}}=(t_k,\ov{X}_{t_k}^{\theta_{t_{k-1}}},I_{t_k})$.\\
Once again, to avoid clumsy notations, we omit the superscript $e= (0, x_0, i)$ and write $Y$ (resp. $\overline{Y}$) rather than $Y^e$ (resp. $\overline{Y}^e$). We mention that, later in our estimates, we make explicit the dependence with respect to this initial value $x_0$.\\

\noindent \begin{rem}
\begin{itemize}\hfill
  \item  In the recursive (backward) scheme (\ref{E1}) and to define $\ov{Y}$ at time $t_k$, we proceed with two steps (the last one is required to ensure the constraint condition at time $t_k$).
  \item	Since $\overline{Y}_{t_k}$ is an approximation of $Y_{{t_k}^-}$, it is measurable w.r.t. $(\overline{X}^{\theta_{t_{k-1}}}_{t_k},I_{t_{k-1}})$.
  \item Since the driver $f$ only depends on $(I, \ov{X})$ (and not on $Z$ or $Y$), we do not need to simulate the martingale part of the (jump-constrained) BSDE \eqref{eq:BSDE}: in particular, we do not provide discretized versions of $Z^e$ and $U^e$ and thus, we do not establish convergence results for the martingale parts. Instead and to prove the convergence of our scheme to the minimal solution $Y$ of (\ref{eq:BSDE}), the crucial point is the fact that relations of the same type as (\ref{eq:FeynmanKac_eq}) can be established for our intermediate schemes. 
\end{itemize}
\end{rem}

\begin{prop}\label{prop:lien_Ybarre_DPE}
For all $k \in \{0,\cdots,N\}$ we have $\overline{Y}_{t_k}=\overline{v}^h_{I_{t_{k-1}}}(t_k,\overline{X}^{\theta_{t_{k-1}}}_{t_k})$, where $\overline{v}^h_i$ solves the dynamic programming equation \eqref{eq-dpe}.
\end{prop}

\begin{proof}
We prove the result by induction noting first that, at time $t_N$, we have\\ $\overline{Y}_{t_N}=g(\overline{X}^{\theta_{t_{N-1}}}_{t_N},I_{t_{N-1}})=\overline{v}^h_{I_{t_{N-1}}}(t_N,\overline{X}^{\theta_{t_{N-1}}}_{t_N})$.\\
\noindent Now let us assume that $\overline{Y}_{t_{k+1}}=\overline{v}^h_{I_{t_{k}}}(t_{k+1},\overline{X}^{\theta_{t_{k}}}_{t_{k+1}})$. Using $\eqref{E1}$ to get the first equality and the recurrence hypothesis to get the second one, we obtain
	\begin{align*}
	\overline{Y}_{t_{k}}&=\max_{j \in A}\left\{	\e(\overline{Y}_{t_{k+1}}|\overline{X}^{\theta_{t_{k-1}}}_{t_{k}},I_{t_{k}}=j )+hf(t_{k},\overline{X}^{\theta_{t_{k-1}}}_{t_{k}},j)-c(t_{k},\overline{X}^{\theta_{t_{k-1}}}_{t_{k}},I_{t_{k-1}},j)\right\}\\
	&=\max_{j \in A}\left\{	\e(\overline{v}^h_{j}(t_{k+1},\overline{X}^{\theta_{t_{k}}}_{t_{k+1}})|\overline{X}^{\theta_{t_{k-1}}}_{t_{k}},I_{t_{k}}=j )+hf(t_{k},\overline{X}^{\theta_{t_{k-1}}}_{t_{k}},j)-c(t_{k},\overline{X}^{\theta_{t_{k-1}}}_{t_{k}},I_{t_{k-1}},j)\right\}.\\
	\end{align*}
	Using pathwise uniqueness of the Euler controlled Markov chain $\ov{X}$ (given in (\ref{eq:eulerapprox_controlled_diff})), the following standard flow property holds $\overline{X}^{\theta_{t_{k}}}_{t_{k+1}}=\overline{X}^{t_{k},\overline{X}^{\theta_{t_{k-1}}}_{t_{k}},I_{t_{k}}}_{t_{k+1}}$. We get

	\begin{align*}
		\overline{Y}_{t_{k}}&=\max_{j \in A}\left\{	\e(\overline{v}^h_{j}(t_{k+1},\overline{X}^{t_{k},x,j}_{t_{k+1}}))_{\Big|x=\overline{X}^{\theta_{t_{k-1}}}_{t_{k}}}+hf(t_{k},\overline{X}^{\theta_{t_{k-1}}}_{t_{k}},j)-c(t_{k},\overline{X}^{\theta_{t_{k-1}}}_{t_{k}},I_{t_{k-1}},j)\right\},\\
		&=\overline{v}^h_{I_{t_{k-1}}}(t_{k},\overline{X}^{\theta_{t_{k-1}}}_{t_{k}}),
	\end{align*}
	which completes the proof.
\end{proof}

\begin{thm}\label{thm:erreur_Y_Ybarre}
Let us assume \ref{hyp:b_sigma}, \ref{hyp:f-g-cout} and \ref{hyp:f-g-cout-i}. We have
	\begin{align*}
	\e|{Y}_{t_k}-\ov{Y}_{t_k}|^2 \le C (1+|x_0|^5)h\left( \log \left( \frac{2T}{h}\right) + 1\right)
  \end{align*}
  where $C$ is a generic constant depending both on $\Lambda(A)$, $T$, $\mbox{diam}(A)$ and all the constants associated with $b, \; \sigma, \;f, \;g,\; c$ (in Assumptions \ref{hyp:b_sigma} and \ref{hyp:f-g-cout}) and on $C_4$, with the constant $C_4$ obtained for $p=4$ in Lemma \ref{lem1}. 
\end{thm}

\begin{proof} 
 $Y_{t_k}$ being given by \eqref{eq:FeynmanKac_eq} and using Proposition \ref{prop:lien_Ybarre_DPE}, it holds
	\begin{align*}
		\e|{Y}_{t_k}-\ov{Y}_{t_k}|^2=\e \left|v_{I_{t_k}}(t_k,X_{t_k})-\ov{v}^h_{I_{t_{k-1}}}(t_k,\ov{X}_{t_k}^{\theta_{t_{k-1}}})\right|^2
	\end{align*}
	To study this difference we introduce $\pm v^h_{I_{t_k}}(t_k,X_{t_k})$, $\pm \ov{v}^h_{I_{t_k}}(t_k,X_{t_k})$ and $\pm \ov{v}^h_{I_{t_{k-1}}}(t_k,X_{t_k})$. Then 
	\begin{align*}
	\e|{Y}_{t_k}-\ov{Y}_{t_k}|^2\le 4&\left(	\e|v_{I_{t_k}}(t_k,X_{t_k})-v^h_{I_{t_k}}(t_k,X_{t_k})|^2 + \e|v^h_{I_{t_k}}(t_k,X_{t_k})-\ov{v}^h_{I_{t_k}}(t_k,X_{t_k})|^2\right.\\
	&\left.\quad +\e|\ov{v}^h_{I_{t_k}}(t_k,X_{t_k})-\ov{v}^h_{I_{t_{k-1}}}(t_k,X_{t_k})|^2+\e|\ov{v}^h_{I_{t_{k-1}}}(t_k,X_{t_k})-\ov{v}^h_{I_{t_{k-1}}}(t_k,\ov{X}_{t_k}^{\theta_{t_{k-1}}})|^2\right).
	\end{align*}	
	We use Theorem \ref{thm:erreur_vi_vih} to bound the first term, Theorem \ref{thm:erreur_vih_vbarreih} to bound the second one, Proposition \ref{prop:lip_vbarre_ih_i} to bound the third one and Proposition \ref{prop:local_lip_vbarre_ih} to bound the last one. We get
	\begin{align*}
	\e|{Y}_{t_k}-\ov{Y}_{t_k}|^2\le &4C^2 \left(h \log \left( \frac{2T}{h}\right)\right)(1+\e|X_{t_k}|^5)+4C^2 h (1+\e|X_{t_k}|^4)\\&+4L_0^2 \e|I_{t_k}-I_{t_{k-1}}|^2+12C^2\e\left( (1+|X_{t_k}|^2+|\ov{X}_{t_k}^{\theta_{t_{k-1}}}|^2) |X_{t_k}-\ov{X}_{t_k}^{\theta_{t_{k-1}}}|^2 \right),
 	\end{align*}
with the (generic) constant $C$ appearing several times above do not depend on $h$ nor $x_0$. Let $N_{t}$ denote the (random) number of jumps of $I$ occurring before $t$. By definition, $(N_t)_t$ is a Poisson process with rate $\Lambda(A)$. Using that $|I_{t_k}-I_{t_{k-1}}|\le \mbox{diam}(A) \ind_{N_{t_k}-N_{t_{k-1}}\neq 0}$, we get
	\begin{align*}
	\e|I_{t_k}-I_{t_{k-1}}|^2\le \mbox{diam}(A)^2 \p(N_{t_k}-N_{t_{k-1}}\neq 0)= 
	\mbox{diam}(A)^2 (1-e^{-\Lambda(A) h})\le  \mbox{diam}(A)^2 \Lambda(A) h e^{\Lambda(A) h}.	\end{align*}
	By using the Cauchy-Schwarz inequality we get
	\begin{align*}
		\e\left( (1+|X_{t_k}|^2+|\ov{X}_{t_k}^{\theta_{t_{k-1}}}|^2) |X_{t_k}-\ov{X}_{t_k}^{\theta_{t_{k-1}}}|^2 \right) &\le 3(1+\|X_{t_k}\|_4^2+ \| \ov{X}_{t_k}^{\theta_{t_{k-1}}}\|_4^2)(\e|X_{t_k}-\ov{X}_{t_k}^{\theta_{t_{k-1}}}|^4)^{\frac{1}{2}}\\
		&\le C  \big( C_4^2(1+|x_0|^2)^2 h\big).
	\end{align*}
The last inequality ensues from Lemma \ref{lem:Lp_estimates_X} and Lemma \ref{lem1}:\\
$\|\sup_{t \in [0,T]} |X_{t}|\|_p + \|\max_{k \in \{0,\cdots,N\}} |\ov{X}_{t_k}|\|_p \le C_p(1+|x_0|)$ and $\| X_{t_k}-\ov{X}_{t_k}^{\theta_{t_{k-1}}} \|_p \le C_p(1+|x_0|)\sqrt{h}$. 
\end{proof}

Let us now consider the following modification of the scheme \eqref{E1} : we replace $\ov{X}$ by its killed version $\ov{X}^D$. 
\begin{align}\label{E2}
	\left\{\begin{array}{l}
		\overline{Y}^D_{t_N}=\m Y^D_{t_N}=g(\overline{X}^{D,\theta_{t_{N-1}}}_{t_N},I_{t_{N-1}}),\\
		\mbox{ and for all } k \in \{N-1,\cdots,0\}\\
		\m Y_{t_{k}}^D( j)
		=\e(\overline{Y}^D_{t_{k+1}}|\overline{X}^{D,\theta_{t_{k-1}}}_{t_{k}},I_{t_{k}}=j )+hf(t_{k},\overline{X}^{D,\theta_{t_{k-1}}}_{t_k},j)\\
		\overline{Y}^D_{t_k}=\max_{j \in A} \{\m Y^D_{t_k}(j) -c(t_k,\overline{X}^{D,\theta_{t_{k-1}}}_{t_k},I_{t_{k-1}},j)\}
	\end{array}\right.
\end{align}
where $\theta_{t_{k}}=(t_k,\overline{X}^D_{t_k},I_{t_k})$.
The following Proposition is equivalent to Proposition \ref{prop:lien_Ybarre_DPE}, we omit the proof. 
\begin{prop}\label{prop:lien_Ybarre_D_DPE}
For all $k \in \{0,\cdots,N\}$, we have $\overline{Y}^D_{t_k}=\overline{v}^{D,h}_{I_{t_{k-1}}}(t_k,\overline{X}^{D,\theta_{t_{k-1}}}_{t_k})$, where $\overline{v}^{D,h}_i$ solves the dynamic programming equation \eqref{eq-dpe-D}.
\end{prop}

\begin{thm}\label{thm:erreur_Ybarre_YbarreD}
	Let us assume \ref{hyp:b_sigma} and \ref{hyp:f-g-cout}. We have
	\begin{align*}
	\e|\ov{Y}_{t_k}-\ov{Y}^D_{t_k}|^2 \le C \varepsilon^2
  \end{align*}
  where $C$ depends on $\Lambda(A)$, $T$, $\mbox{diam}(A)$, $b, \sigma, f,g,c$ and $C_4$.
\end{thm}

\begin{proof}
	\begin{align*}
		\e|\ov{Y}_{t_k}-\ov{Y}^D_{t_k}|^2=\e \left|\ov{v}^h_{I_{t_{k-1}}}(t_k,\ov{X}^{\theta_{t_{k-1}}}_{t_k})-\ov{v}^{D,h}_{I_{t_{k-1}}}(t_k,\ov{X}_{t_k}^{D,\theta_{t_{k-1}}})\right|^2
	\end{align*}
	To study this difference we introduce $\pm \ov{v}^h_{I_{t_{k-1}}}(t_k,\ov{X}_{t_k}^{D,\theta_{t_{k-1}}})$. Then 
	\begin{align*}
	\e|\ov{Y}_{t_k}-\ov{Y}^D_{t_k}|^2\le 2&\left(\e \left|\ov{v}^h_{I_{t_{k-1}}}(t_k,\ov{X}^{\theta_{t_{k-1}}}_{t_k})-\ov{v}^{h}_{I_{t_{k-1}}}(t_k,\ov{X}_{t_k}^{D,\theta_{t_{k-1}}})\right|^2\right.\\
	&\;\; \left. +\e \left|\ov{v}^{h}_{I_{t_{k-1}}}(t_k,\ov{X}^{D,\theta_{t_{k-1}}}_{t_k})-\ov{v}^{D,h}_{I_{t_{k-1}}}(t_k,\ov{X}_{t_k}^{D,\theta_{t_{k-1}}})\right|^2\right).
	\end{align*}	
	Using Propositions \ref{prop:local_lip_vbarre_ih} and \ref{prop:error_between_v_barre_and_v_barre_D} gives
	\begin{align*}
	\e|\ov{Y}_{t_k}-\ov{Y}^D_{t_k}|^2&\le C\e \left((1+|\ov{X}^{\theta_{t_{k-1}}}_{t_k}|+|\ov{X}^{D,\theta_{t_{k-1}}}_{t_k}|)^2|\ov{X}^{\theta_{t_{k-1}}}_{t_k}-\ov{X}^{D,\theta_{t_{k-1}}}_{t_k}|^2\right)\\
	&\;\; +C\e \left((1+|\ov{X}^{D,\theta_{t_{k-1}}}_{t_k}|^2) \varepsilon^2\right)\\
	&\le C(1+C_4^2) \varepsilon^2.
	\end{align*}
	The last inequality ensues from $|\ov{X}^{\theta_{t_{k-1}}}_{t_k}|\le |\ov{X}^{\theta_{t_{k-1}}}_{t_k}-\ov{X}^{D,\theta_{t_{k-1}}}_{t_k}|+|\ov{X}^{D,\theta_{t_{k-1}}}_{t_k}|$ and Equation \eqref{eq: error_killed_X}.
\end{proof}

\subsection{Computation of the conditional expectation}
 Referring to paragraph 4.1 and 4.2 (for notations) is it sufficient to fix $R$ large enough such that $x_0$ is in $D$ and condition (\ref{eq: error_killed_X}) remains true. $D$ is a domain in $\rset^d$ containing $x_0$, that is $D=[-R,R]^d$ and partition it into small hypercubes of edge $\delta$. Thus $D=\cup_{i_1,\cdots,i_d} D_{i_1,\cdots,i_d}$ where $i_j \in \{0,\cdots K-1\}$ for all $j \in \{1,\cdots,d\}$ and $K$ is s.t. $\delta K=2R$ meaning that $D_{i_1,\cdots,i_d}=]-R+i_1 \delta,-R+(i_1+1)\delta]\times \cdots \times ]-R+i_d \delta,-R+(i_d+1)\delta]$.\\

\noindent We then associate a family of indicator functions $p=(p_0, p_1, \cdots, p_{K^{d-1}} )$ as follows:
for any $q =i_1+K i_2+ \cdots K^{d-1} i_d $ \footnote{Such an integer $q$ is canonically associated with the multi index $(i_1 , \cdots, i_{d}$). }
 $$\displaystyle{ \forall \; x\in \mathbb{R} ^d \quad \quad p_q (x)=   \mathbf{1}_{ D_{ i_1, \cdots, i_{ d} } } (x )  }.$$
We set $\overline{K} =K^d$ and, for each $k$ in $\{0, \cdots, N\}$, we introduce  $\mathcal{S}^k  =\{\lambda \cdot p(\ov{X}^{\theta_{t_{k-1}}}_{t_k}), \lambda \in \rset^{\ov{K}}\}$,
which is a closed convex subset of $\mb L^2(\m F_{t_k},\p)$ and $\m P_k$ is the associate projection operator defined as follows: for any random variable $U$ of $\mb L^2(\m F_T,\p)$, 

\begin{align*}
	&\hat{\lambda}_k(U)=\arg \inf_{\lambda \in \rset^{\ov{K}}} \e\left((\lambda \cdot p(\ov{X}^{\theta_{t_{k-1}}}_{t_k})-U)^2\right),\\
&\m P_k(U):=\hat{\lambda}_k(U)\cdot p(\ov{X}^{\theta_{t_{k-1}}}_{t_k})=\sum_{q=1}^{\ov{K}} \hat{\lambda}^q_k(U)\cdot p_q(\ov{X}^{\theta_{t_{k-1}}}_{t_k}).
\end{align*}



Using this operator the scheme \eqref{E2} becomes
\begin{align}\label{E3}
	\left\{\begin{array}{l}
		\ov{Y}^{\pi}_{t_N}= \ov{\m Y}^\pi_{t_N}=g(\ov{X}^{D,\theta_{t_{N-1}}}_{t_N},I_{t_{N-1}}),\\
		\mbox{ and for all } k \in \{N-1,\cdots,0\}\\
		 \ov{\m Y}^{\pi}_{t_k}=\m P_k(\ov{Y}^{\pi}_{t_{k+1}})+hf(t_k,\ov{X}^{D,\theta_{t_{k-1}}}_{t_k},I_{t_k})\\
		\ov{Y}^{\pi}_{t_k}=\max_{j \in A} \left\{\ov{\m Y}^{\pi}_{t_k}-c(t_k,\ov{X}^{D,\theta_{t_{k-1}}}_{t_k},I_{{t_{k-1}}},j)\right\}
	\end{array}\right.
\end{align}
As in \cite{KLP_14} this scheme implies that $\ov{Y}^{\pi}_{t_{k}}$ is not a projection because $\hat{\lambda}_k(\ov{Y}^{\pi}_{t_{k+1}})$ is computed by using the random variable $I_{t_{k}}$. We thus replace it by  
\begin{align*}
	&\hat{\lambda}_{k}(U_j)= \arg \inf_{\lambda \in \rset^{\ov{K}}} \underbrace{\e\left((\lambda \cdot p(\ov{X}^{D,\theta_{t_{k-1}}}_{t_k})-U_j)^2\right)}_{=\e\left((\lambda \cdot p(\ov{X}^{D,\theta_{t_{k-1}}}_{t_k})-U)^2|I_{t_k}=j\right)}\\
	&\m P_{k,j}(U)=\hat{\lambda}_{k,j}(U)\cdot p(\ov{X}^{D,\theta_{t_{k-1}}}_{t_k})=\sum_{q=1}^{\ov{K}} \hat{\lambda}^q_{k,j}(U)\cdot p_q(\ov{X}^{D,\theta_{t_{k-1}}}_{t_k}).
\end{align*}
Since $(p_q)_{q=1,\cdots,\ov{K}}$ are the hypercubes functions, we have
\begin{align*}
	\hat{\lambda}^q_{k,j}(U)=\frac{1}{\p(\ov{X}^{D,\theta_{t_{k-1}}}_{t_k} \in D_q|I_{t_k}=j)}\e(\ind_{\ov{X}^{D,\theta_{t_{k-1}}}_{t_k} \in D_q} U|I_{t_k}=j)=\e(U|\ov{X}^{D,\theta_{t_{k-1}}}_{t_k} \in D_q,I_{t_k}=j).
\end{align*}
The use of hypercubes functions to approximate conditional expectations has been studied in \cite{GLW_05} and in \cite{GT16}. Using this new operator the scheme \eqref{E3} becomes
\begin{align}\label{E4}
	\left\{\begin{array}{l}
		\hat{Y}^D_{t_N}= \hat{\m Y}^D_{t_N}=g(\ov{X}^{D,\theta_{t_{N-1}}}_{t_N},I_{t_{N-1}}),\\
		\mbox{ and for all } k \in \{N-1,\cdots,0\}\\
		\hat{\m Y}^{D,j}_{t_k}=\m P_{k,j}(\hat{Y}^D_{t_{k+1}})+hf(t_k,\ov{X}^{D,\theta_{t_{k-1}}}_{t_k},j)\\
		\hat{Y}^D_{t_k}=\max_{j \in A} \left\{\hat{\m Y}^{D,j}_{t_k}-c(t_k,\ov{X}^{D,\theta_{t_{k-1}}}_{t_k},I_{{t_{k-1}}},j)\right\}
	\end{array}\right.
\end{align}

Let $x \in D$ and let denote by $D(x)$ the unique hypercube containing $x$. We extend the definition of $\hat{\lambda}_{k,j}$. Let $U$ be a r.v. $\mathcal{F}_{t_{k+1}}$-measurable, we have

\begin{align*}
	\hat{\lambda}^x_{k,j}(U):=\frac{1}{\p(\ov{X}^{D,\theta_{t_{k-1}}}_{t_k} \in D(x)|I_{t_k}=j)}\e(\ind_{\ov{X}^{D,\theta_{t_{k-1}}}_{t_k} \in D(x)} U|I_{t_k}=j)=\e(U|\ov{X}^{D,\theta_{t_{k-1}}}_{t_k} \in D(x),I_{t_k}=j)
\end{align*}

\begin{rem}
	For all $x \in D$, we have $\hat{\lambda}^x_{k,j}(U)=\hat{\lambda}_{k,j}(U)\cdot p(x)$. 
\end{rem}

\begin{prop}\label{lem:probrep_hat_v_Dh} The numerical solution of \eqref{E4} has the following representation $\hat{Y}^D_{t_k}=\hat{v}^{D,h}_{I_{t_{k-1}}}(t_k,\ov{X}^{D,\theta_{t_{k-1}}}_{t_k})$ where
	$\hat{v}_i^{D,h}$ solves the following dynamic programming equation
	\begin{align}\label{eq-dpe-h}
		\left\{ \begin{array}{l}
			\hat{v}_i^{D,h}(t_N,x)=g(x,i),\\
			\hat{v}_i^{D,h}(t_k,x)=\max_{j \in A} \{\hat{\lambda}^x_{k,j}(\hat{v}_j^{D,h}(t_{k+1},\ov{X}^{D,\theta_{t_k}}_{t_{k+1}}))+f(t_k,x,j)h-c(t_k,x,i,j)\}
		\end{array}
		\right.
	\end{align}
	for $k=N-1,\cdots,0$, $(i,x) \in A \times \rset^d$.
\end{prop}

\begin{proof}
	We prove the result of Proposition (\ref{lem:probrep_hat_v_Dh}) by Backward induction. \\ At time $t_N$ we have $$\hat{Y}^D_{t_N}=g(\overline{X}^{D,\theta_{t_{N-1}}}_{t_N},I_{t_{N-1}})=\hat{v}^{D,h}_{I_{t_{N-1}}}(t_N,\overline{X}^{D,\theta_{t_{N-1}}}_{t_N}). $$ Now let us assume that $\hat{Y}^D_{t_{k+1}}=\hat{v}^{D,h}_{I_{t_{k}}}(t_{k+1},\overline{X}^{D,\theta_{t_{k}}}_{t_{k+1}})$. Using \eqref{E4} to get the first equality and the recurrence hypothesis to get the second one, we obtain
	\begin{align*}
	\hat{Y}^D_{t_{k}}&=\max_{j \in A}\left\{ \m P_{k,j}	(\hat{Y}^D_{t_{k+1}})+hf(t_{k},\overline{X}^{D,\theta_{t_{k-1}}}_{t_{k}},j)-c(t_{k},\overline{X}^{D,\theta_{t_{k-1}}}_{t_{k}},I_{t_{k-1}},j)\right\}\\
	&=\max_{j \in A}\left\{	\hat{\lambda}_{k,j}(\hat{v}^{D,h}_{j}(t_{k+1},\overline{X}^{D,\theta_{t_k}}_{t_{k+1}}))\cdot p(\overline{X}^{D,\theta_{t_{k-1}}}_{t_{k}})+hf(t_{k},\overline{X}^{D,\theta_{t_{k-1}}}_{t_{k}},j)-c(t_{k},\overline{X}^{D,\theta_{t_{k-1}}}_{t_{k}},I_{t_{k-1}},j)\right\}.\\
	\end{align*}
	Then we get $\hat{Y}^D_{t_{k}}=\hat{v}^{D,h}_{I_{t_{k-1}}}(t_{k},\overline{X}^{D,\theta_{t_{k-1}}}_{t_{k}})$.	
\end{proof}

\begin{lemme}\label{lem:bound_chapeau_v_Dh} For all $x \in D$, for all $k \in \{0,\cdots,N\}$, we have $|\hat{v}^{D,h}_i(t_k,x)|\le C\sqrt{d}R$ where $C$ depends on $T$ and on the constants related to $f$ and $g$.
\end{lemme}

\begin{proof}
	We prove the result by induction. Since $\hat{v}^{D,h}_i(t_N,x)=g(x,i)$ we claim \\ $|\hat{v}^{D,h}_i(t_N,x)|\le |g(x,i)-g(0,i)|+|g(0,i)|\le L_g|x|+g_0\le \max(L_g,g_0)(1+|x|):=g_{\infty}(1+|x|)$.
	\begin{align*}
		\hat{v}_i^{D,h}(t_{N-1},x)&=\max_{j \in A} \{\hat{\lambda}^x_{k,j}(\hat{v}_j^{D,h}(t_{N},\ov{X}^{D,\theta_{t_{N-1}}}_{t_{N}}))+f(t_k,x,j)h-c(t_k,x,i,j)\}\\
		&\le (g_{\infty}+L_fh)(1+ \sqrt{d}R). 
	\end{align*}
	On the other side we have
	\begin{align*}
		\hat{v}_i^{D,h}(t_{N-1},x)\ge \hat{\lambda}^x_{k,i}(\hat{v}_i^{D,h}(t_{N},\ov{X}^{D,\theta_{t_{N-1}}}_{t_{N}}))+f(t_k,x,i)h\ge -(g_{\infty}+L_fh)(1+\sqrt{d}R).
	\end{align*}
	Then $|\hat{v}_i^{D,h}(t_{N-1},x)|\le (g_{\infty}+L_fh)(1+\sqrt{d}R). $ Iterating the proof it gives \\ $|\hat{v}_i^{D,h}(t_{N-k},x)|\le (g_{\infty}+L_fkh)(1+\sqrt{d}R).$
\end{proof}

\begin{thm}\label{thm:erreur_vbarre_vchapeau} Let us assume \ref{hyp:b_sigma} and \ref{hyp:f-g-cout}.
	For all $(t_k,x,j) \in \mathbb{T}_h \times D \times A$, we have
	\begin{align*}
		|\ov{v}^{D,h}_i(t_k,x)-\hat{v}^{D,h}_i(t_k,x)|\le C(1+2\sqrt{d}R)(T-t_k)\frac{\varepsilon+\delta}{h}\le C \sqrt{d}R\frac{\varepsilon+\delta}{h}
	\end{align*}
	where $C$ depends on T and on the constants related to $b,\sigma, f,g$ and $c$.\\
\end{thm}

\begin{proof} Let $E_k:=\sup_{x \in D, j \in A} |\hat{v}^{D,h}_j(t_k,x)-\ov{v}^{D,h}_j(t_k,x)|$.
	\begin{align*}
		\hat{v}_i^{D,h}(t_k,x)&=\max_{j \in A} \{\hat{\lambda}^x_{k,j}(\hat{v}_j^{D,h}(t_{k+1},\ov{X}^D_{t_{k+1}}))+f(t_k,x,j)h-c(t_k,x,i,j)\}\\
		&=\max_{j \in A} \left\{ \e(\ov{v}^{D,h}_j(t_{k+1},\ov{X}^{D,h,t_k,x,j}_{t_{k+1}})) + f(t_k,x,j)h-c(t_k,x,i,j)\right. \\
		&\quad \quad \quad +\left. \hat{\lambda}^x_{k,j}(\hat{v}_j^{D,h}(t_{k+1},\ov{X}^D_{t_{k+1}}))-\hat{\lambda}^x_{k,j}(\ov{v}_j^{D,h}(t_{k+1},\ov{X}^D_{t_{k+1}}))\right. \\
		&\quad \quad \quad +\left. \hat{\lambda}^x_{k,j}(\ov{v}_j^{D,h}(t_{k+1},\ov{X}^D_{t_{k+1}}))-\e(\ov{v}^{D,h}_j(t_{k+1},\ov{X}_{t_{k+1}}^{D,h,t_k,x,j}))\right\}\\
		&\le \max_{j \in A} A_1(j,t_k,x)+\max_{j \in A} A_2(j,t_k,x)+\max_{j \in A} A_3(j,t_k,x)
	\end{align*}
	We now control the three terms separately.
	By definition, $\max_{j \in A} A_1(j,t_k,x)=\ov{v}_i^{D,h}(t_k,x)$. We also claim
	\begin{align*}
		A_2(j,t_k,x)&=\hat{\lambda}^x_{k,j}(\hat{v}_j^{D,h}(t_{k+1},\ov{X}^D_{t_{k+1}}))-\hat{\lambda}^x_{k,j}(\ov{v}_j^{D,h}(t_{k+1},\ov{X}^D_{t_{k+1}}))\\
		&=\e\left(\hat{v}_j^{D,h}(t_{k+1},\ov{X}^D_{t_{k+1}})-\ov{v}_j^{D,h}(t_{k+1},\ov{X}^D_{t_{k+1}})|\ov{X}_{t_k}^{D,t_{k-1}} \in D(x),I_{t_k}=j \right) \le E_{k+1}.
	\end{align*}
	It remains to control $A_3$. Since

 $$  \displaystyle{ \min_{y \in D(x)} \e(\ov{v}^{D,h}_j(t_{k+1},\ov{X}_{t_{k+1}}^{D,t_k,y,j}))  \le  \hat{\lambda}^x_{k,j}(\ov{v}_j^{D,h}(t_{k+1},\ov{X}^D_{t_{k+1}}))  \le  \max_{y \in D(x)}\e(\ov{v}^{D,h}_j(t_{k+1},\ov{X}_{t_{k+1}}^{D,t_k,y,j})) }, $$
 with $ \ov{v}^{D,h}(\cdot)$ introduced in \eqref{eq-dpe-D}. We deduce

	\begin{align*}
	A_3(j,t_k,x) & =
	\hat{\lambda}^x_{k,j}(\ov{v}_j^{D,h}(t_{k+1},
	\ov{X}^D_{t_{k+1}})  )-\e(\ov{v}^{D,h}_j(t_{k+1},
	\ov{X}^{D,t_k,x,j}_{t_{k+1}  } )) \\
	& \le \max_{y \in D(x)} \e(\ov{v}^{D,h}_j(t_{k+1},\ov{X}_{t_{k+1}}^{D,t_k,y,j} ))   -\min_{y \in D(x)} \e(\ov{v}^{D,h}_j(t_{k+1},\ov{X}_{t_{k+1}}^{D,t_k,y,j})).
     \end{align*}
Due to Proposition \ref{prop:local_lip_vbarre_ih}, $\ov{v}^{h} $ is locally Lipschitz continuous w.r.t $x$. Since $\ov{v}^{h} $ and $\ov{v}^{D,h} $ coincide in $D$ and thus on $D(x)$ both maximum and minimum above are attained on $D(x)$ at $\ov{y}$ and $\underline{y}$, 
	\begin{align*}
	   A_3(j,t_k,x)
		 & = \e(\ov{v}^{D,h}_j(t_{k+1},\ov{X}_{t_{k+1}}^{D,t_k,\ov{y},j}))-\e(\ov{v}^{D,h}_j(t_{k+1},\ov{X}_{t_{k+1}}^{D,t_k,\underline{y},j}))\\
		&\le \e(|\ov{v}^{D,h}_j(t_{k+1},\ov{X}_{t_{k+1}}^{D,t_k,\ov{y},j})-\ov{v}^{h}_j(t_{k+1},\ov{X}_{t_{k+1}}^{D,t_k,\ov{y},j})|)\\
		&+\e(|\ov{v}^{h}_j(t_{k+1},\ov{X}_{t_{k+1}}^{D,t_k,\ov{y},j}))-\ov{v}^{h}_j(t_{k+1},\ov{X}_{t_{k+1}}^{D,t_k,\underline{y},j}|)\\
		&+\e(|\ov{v}^{h}_j(t_{k+1},\ov{X}_{t_{k+1}}^{D,t_k,\underline{y},j})-\ov{v}^{D,h}_j(t_{k+1},\ov{X}_{t_{k+1}}^{D,t_k,\underline{y},j})|)
	\end{align*}
	The first and third term of the right-hand side are bounded by using Proposition \ref{prop:error_between_v_barre_and_v_barre_D}. The second term is bounded by using  Proposition \ref{prop:local_lip_vbarre_ih}.
	We thus get
	\begin{align*}
		A_3(j,t_k,x)\le & C \varepsilon (1+\e(|\ov{X}_{t_{k+1}}^{D,t_k,\ov{y},j}|)+\e(|\ov{X}_{t_{k+1}}^{D,t_k,\underline{y},j}|))\\
		&+C\e((1+|\ov{X}_{t_{k+1}}^{D,t_k,\ov{y},j}|+|\ov{X}_{t_{k+1}}^{D,t_k,\underline{y},j}|)(|\ov{X}_{t_{k+1}}^{D,t_k,\overline{y},j}-\ov{X}_{t_{k+1}}^{D,t_k,\underline{y},j}|))\\
		& \le C \varepsilon (1+2\sqrt{d}R)+C(1+2 \sqrt{d}R)\e(|\ov{X}_{t_{k+1}}^{D,t_k,\overline{y},j}-\ov{X}_{t_{k+1}}^{D,t_k,\underline{y},j}|)
	\end{align*}
	We also have
	\begin{align*}
		\e(|\ov{X}_{t_{k+1}}^{D,t_k,\overline{y},j}-\ov{X}_{t_{k+1}}^{D,t_k,\underline{y},j}|)&\le \e(|\ov{X}_{t_{k+1}}^{D,t_k,\overline{y},j}-\ov{X}_{t_{k+1}}^{t_k,\ov{y},j}|)+\e(|\ov{X}_{t_{k+1}}^{t_k,\overline{y},j}-\ov{X}_{t_{k+1}}^{t_k,\underline{y},j}|)+\e(|\ov{X}_{t_{k+1}}^{t_k,\underline{y},j}-\ov{X}_{t_{k+1}}^{D,t_k,\underline{y},j}|)\\
		&\le 2\varepsilon + C|\overline{y}-\underline{y}|\le 2\varepsilon+ \sqrt{d} \delta\le \sqrt{d}(2\varepsilon+\delta)
	\end{align*}
	
	This gives 
\begin{align*}
		A_3(j,t_k,x)&\le C \sqrt{d}(1+2R)(\varepsilon+\delta),\\
		\hat{v}_i^h(t_k,x)-\ov{v}_i^h(t_k,x) &\le E_{k+1}+C\sqrt{d}(1+2R)(\varepsilon+\delta)
\end{align*}
	$	. $\\
	Since the same inequality holds for $\ov{v}_i^h(t_k,x)-\hat{v}_i^h(t_k,x)$, we obtain the following induction
	\begin{align*}
		&E_N=0,\\
		&E_k \le E_{k+1}+C\sqrt{d}(1+2R)(\varepsilon+\delta),\;\; \forall k \in \{0,\cdots,N-1\}.
	\end{align*} 
	
	We finally get $$E_k\le C\sqrt{d}(1+2R)(N-k)(\varepsilon+\delta).$$
	Since $N-k \le N = \frac{T}{h}$, the result follows.\\
\end{proof}
Applying now Theorem \ref{thm:erreur_vbarre_vchapeau} together with the representations $\ov{Y}^D_{t_k}$ and $\hat{Y}^D_{t_k}$ obtained in Propositions \ref{prop:lien_Ybarre_D_DPE} and \ref{lem:probrep_hat_v_Dh}, we get 

\begin{cor}\label{cor:erreur_YbarreD_Ychapeau}
  Let us assume \ref{hyp:b_sigma} and \ref{hyp:f-g-cout}. 
  We have
  \begin{align*}
	\e|\ov{Y}^D_{t_k}-\hat{Y}^D_{t_k}|^2 \le C d R^2\frac{\varepsilon^2+ \delta^2}{h^2},
  \end{align*}
  where $C$ depends on $T$ and on the constants related to $b,\sigma,f,g$ and $c$.
\end{cor}

\subsection{Monte Carlo approximation}
We generate $M$ i.i.d. samples of $(\xi_i)_i\ge 1$, $(\tau_i)_i\ge 1$ and $W$. This enables to get $M$ samples of $(I_t)_t$ and $(\ov{X}^D_t)_t$:
for all $m$ in $\{1,\cdots,M\}$ 
\begin{align*}
	\left\{ \begin{array}{l}
		\ov{X}^{D,m}_{t_0}=x_0, \\
		\mbox{ for all } k \in \{1,\cdots,N\}:\\
\ov{X}^{D,m}_{t_k}=\ov{X}^{D,m}_{t_{k-1}}+hb(t_{k-1},\ov{X}^{D,m}_{t_{k-1}},I^{m}_{t_{k-1}})+\sigma(t_{k-1},\ov{X}^{D,m}_{t_{k-1}},I^{m}_{t_{k-1}})\Delta W^m_{t_k}
	\end{array}\right.
\end{align*}
where $\Delta W^m_{t_k}:=W^m_{t_{k+1}}-W^m_{t_k}$.
From \eqref{E4}, we get
\begin{align}\label{E5}
	\left\{\begin{array}{l}
		\tilde{Y}^{D,m}_{t_N}= \tilde{\m Y}^{D,m}_{t_N}=g(\ov{X}^{D,m}_{t_N},I^m_{t_{N-1}}),\\
		\mbox{ and for all } k \in \{N-1,\cdots,0\}\\
		\tilde{\m Y}^{D,j,m}_{t_k}=\m P^{M,m}_{k,j}((\tilde{Y}_{t_{k+1}}^{D,q})_q)+hf(t_k,\ov{X}^{D,m}_{t_k},j)\\
		\tilde{Y}^{D,m}_{t_k}=\max_{j \in A} \left \{\tilde{\m Y}^{D,j,m}_{t_k}-c(t_k,\ov{X}^{D,m}_{t_k},I^m_{{t_{k-1}}},j)\right\}
	\end{array}\right.
\end{align}
where $(\tilde{Y}_{t_{k+1}}^{D,q})_q$ means that we consider the sample $(\tilde{Y}_{t_{k+1}}^{D,q})_{1\le q \le M}$ and 
\begin{align*}
	&\m P^{M,m}_{k,j}((\tilde{Y}^{D,q}_{t_{k+1}})_q)=\hat{\lambda}^M_{k,j}((\tilde{Y}^{D,q}_{t_{k+1}})_q)\cdot p(\ov{X}^{D,m}_{t_k})=\sum_{q=1}^{\ov{K}} \hat{\lambda}^{M,q}_{k,j}((\tilde{Y}^{D,q}_{t_{k+1}})_q) p_q(\ov{X}^{D,m}_{t_k})\\
&\mbox{ and }\hat{\lambda}^M_{k,j}((\tilde{Y}^{D,q}_{t_{k+1}})_q)=\arg \inf_{\lambda \in \rset^{\ov{K}}}\frac{1}{\#B_j}\sum_{q \in B_j} \left(\lambda \cdot p(\ov{X}^{D,q}_{t_k})-\tilde{Y}^{D,q}_{t_{k+1}} \right)^2,
\end{align*}
where $B_j=\{q \in \{1,\cdots,M\} \mbox{ s.t. }I^q_{t_{k}}=j\}$.\\

\begin{rem}
	Practically, if $B_j$ is empty, we put $\hat{\lambda}^M_{k,j}((\tilde{Y}^{D,q}_{t_{k+1}})_q)=0$.
\end{rem}

The summation $\sum_{q \in B_j} \left(\lambda \cdot p(\ov{X}^{D,q}_{t_k})-\tilde{Y}^{D,q}_{t_{k+1}} \right)^2$ means that we only consider the trajectories such that $I_{t_{k}}=j$.

Since the basis functions are the hypercubes, we get
\begin{align*}
	\hat{\lambda}^{M,q}_{k,j}((U^q)_q)=\frac{\frac{1}{\#B_j}\sum_{q \in B_j} U^q \ind_{\ov{X}^{D,q}_{t_k} \in D_q}}{\frac{1}{\#B_j}\sum_{q \in B_j} \ind_{\ov{X}^{D,q}_{t_k} \in D_q}} \ind_{\mathcal{M}^q_{k,j} \neq \emptyset}
\end{align*}
where $\mathcal{M}_{k,j}^q:=\{q \in  \{1, \cdots, M \}  : \overline{X}^{D,q}_{t_k}\in D_q,I^q_{t_k}=j\}$.\\

For any $x \in D$, we again denote $D(x)$ the unique hypercube containing $x$. We extend the definition of $\hat{\lambda}^M_{k,j}$ :

\begin{align*}
	\hat{\lambda}^{M,x}_{k,j}((U^q)_q):=\frac{\frac{1}{\#B_j}\sum_{q \in B_j} U^q \ind_{\ov{X}^{D,q}_{t_k} \in D(x)}}{\frac{1}{\#B_j}\sum_{q \in B_j} \ind_{\ov{X}^{D,q}_{t_k} \in D(x)}}\ind_{\mathcal{M}_{k,j}^x \neq \emptyset}=\frac{\frac{1}{M}\sum_{q=1}^M U^q \ind_{\ov{X}^{D,q}_{t_k} \in D(x)}\ind_{I^q_{t_k}=j}}{\frac{1}{M}\sum_{q=1}^M \ind_{\ov{X}^{D,q}_{t_k} \in D(x)}\ind_{I^q_{t_k}=j}}\ind_{\mathcal{M}_{k,j}^x  \neq \emptyset}
\end{align*}
where $\mathcal{M}_{k,j}^{x}:=\{q \in \{1,\cdots,M\} : \overline{X}^{D,q}_{t_k}\in D(x),I^q_{t_k}=j\}$ and $M_{k,j}^{x}=\# \mathcal{M}_{k,j}^{x}$. 
\begin{rem}\label{rem2}
	For all $x \in D$, we have $\hat{\lambda}^{M,x}_{k,j}((U^q)_q)=\hat{\lambda}^M_{k,j}((U^q)_q)\cdot p(x)$. If $x \notin D$, we have $\hat{\lambda}^{M,x}_{k,j}((U^q)_q):=0$.
\end{rem}

\begin{prop}\label{prob_rep_tildeY_D_and_DPE} $\tilde{Y}^{D,m}_{t_k}:=\tilde{v}^{D,h}_{I^m_{t_{k-1}}}(t_k,\ov{X}^{D,\theta_{t_{k-1}},m}_{t_k})$ where 
	$\tilde{v}_i^{D,h}$ solves the following dynamic programming equation
	\begin{align}\label{eq-dpe-h-2}
		\left\{ \begin{array}{l}
			\tilde{v}_i^{D,h}(t_N,x)=g(x,i),\\
			\tilde{v}_i^{D,h}(t_k,x)=\max_{j \in A} \{\hat{\lambda}^{M,x}_{k,j}((\tilde{v}_j^{D,h}(t_{k+1},\ov{X}^{D,q}_{t_{k+1}}))_q)+f(t_k,x,j)h-c(t_k,x,i,j)\}
		\end{array}
		\right.
	\end{align}
	for $k=N-1,\cdots,0$, $(i,x) \in A \times \rset^d$.
\end{prop}

\begin{rem}
$\tilde{v}^{D,h}_i(t_k,x)$ (defined for $0\le k \le N-1$) is a random variable depending on $(I^m_{t_j},\ov{X}^{D,m}_{t_j})_{1\le m \le M,k+1 \le j \le N}$.
\end{rem}

\begin{lemme}\label{lem:bound_tilde_v_Dh}
	The dynamic programming equation gives that, for all $x \in D$, we have\\ $|\tilde{v}^{D,h}_i(t_k,x)|\le C \sqrt{d}R$, where the constant $C$ depends on $T$ and on some constants depending on $f$ and $g$.
\end{lemme}

\begin{proof}
	If $U\le c$ , $\hat{\lambda}^{M,x}_{k,j}((U^q)_q)\le c$. Then we follow the proof of Lemma \ref{lem:bound_chapeau_v_Dh} to get the result.
\end{proof}

\begin{proof}
	We prove the result of Proposition \ref{prob_rep_tildeY_D_and_DPE} by induction.
	At time $t_N$ we have  
	$$\tilde{Y}^{D,m}_{t_N}=g(\overline{X}^{D,\theta_{t_{N-1}},m}_{t_N},I^m_{t_{N-1}})=\tilde{v}^{D,h}_{I^m_{t_{N-1}}}(t_N,\overline{X}^{D,\theta_{t_{N-1}},m}_{t_N}). $$ Now let us assume that $\tilde{Y}^{D,m}_{t_{k+1}}=\tilde{v}^{D,h}_{I^m_{t_{k}}}(t_{k+1},\overline{X}^{D,\theta_{t_{k}},m}_{t_{k+1}})$. Using \eqref{E5} to get the first equality and the recurrence hypothesis to get the second one, we obtain
	\begin{align*}
	\tilde{Y}^{D,m}_{t_{k}}&=\max_{j \in A}\left\{ \m P^{M,m}_{k,j}	((\tilde{Y}^{D,q}_{t_{k+1}})_q)+hf(t_{k},\overline{X}^{D,\theta_{t_{k-1}},m}_{t_{k}},j)-c(t_{k},\overline{X}^{D,\theta_{t_{k-1}},m}_{t_{k}},I^m_{t_{k-1}},j)\right\}\\
	&=\max_{j \in A}\left\{	\hat{\lambda}^M_{k,j}((\tilde{Y}^{D,q}_{t_{k+1}})_q)\cdot p(\overline{X}^{D,\theta_{t_{k-1}},m}_{t_{k}})+hf(t_{k},\overline{X}^{D,\theta_{t_{k-1}},m}_{t_{k}},j)-c(t_{k},\overline{X}^{D,\theta_{t_{k-1}},m}_{t_{k}},I^m_{t_{k-1}},j)\right\}.\\
	\end{align*}

Using the induction hypothesis and Remark \ref{rem2}, we get $\tilde{Y}^{D,m}_{t_{k}}=\tilde{v}^h_{I^m_{t_{k-1}}}(t_{k},\overline{X}^{D,\theta_{t_{k-1}},m}_{t_{k}})$.	
\end{proof}
In the following we denote $p(t_k,R,\delta)=\min_{D_j \in D}\p(\ov{X}^D_{t_k} \in D_j)$ and $\Lambda_j=\frac{\Lambda(j)}{\Lambda(A)}$. The existence of such a stricly positive real $ p(t_k,R,\delta)$ is discussed in \cite{ACLP14}, example (3.2) in Subsection 3.1.4.

\begin{lemme}\label{lem:max_lambda_chapeau}
	Let $(U^1,\cdots,U^M)$ be a sample $\mathcal{F}_{t_{k+1}}$-measurable and s.t. for all $q$, $|U^{q}|\le L$, where $L$ denotes a deterministic constant. We have
	 
	 \begin{align*}
		\e\left(\max_{j \in A}\left|\hat{\lambda}^{\ov{X}_{t_k}^{D,m}}_{k,j}(U^q)-\hat{\lambda}^{M,\ov{X}_{t_k}^{D,m}}_{k,j}((U^{q})_q)\right|^2\ind_{\mathcal{M}_{k,j}^{\ov{X}_{t_k}^{D,m}} \neq \emptyset}\right)\le  \frac{160 L^2}{p(t_k,R,\delta)}\frac{(\# A)}{min_{j \in A} \Lambda_j}\left(\frac{1}{M}+\frac{1}{M^2 p(t_k,R,\delta)}\right) 
	 \end{align*}
	
\end{lemme}

\begin{proof}
	We have $|\hat{\lambda}^{M,\ov{X}_{t_k}^{D,m}}_{k,j}((U^q)_q)| + |\hat{\lambda}^{\ov{X}_{t_k}^{D,m}}_{k,j}(U^q)| \le 2 L$.
 As in the proof of \cite[Lemma 3.6]{ACLP14}, we introduce

\begin{align*}
	&\hat{e}_j:=\frac{1}{M}\sum_{q=1}^M U^q \ind_{\ov{X}^{D,q}_{t_k} \in D(\ov{X}_{t_k}^{D,m})}\ind_{I^q_{t_k}=j}, \;\; e_j:=\e(U \ind_{\ov{X}^D_{t_k} \in D(\ov{X}_{t_k}^{D,m})}\ind_{I_{t_k}=j})\\
	&\hat{p}_j:=\frac{1}{M}\sum_{q=1}^M \ind_{\ov{X}^{D,q}_{t_k} \in D(\ov{X}_{t_k}^{D,m})}\ind_{I^q_{t_k}=j},\;\; p_j:=\p(\ov{X}^D_{t_k} \in D(\ov{X}_{t_k}^{D,m}),I_{t_k}=j).
\end{align*}

	Since $p_j=\p(\ov{X}_{t_k} \in D(\ov{X}^{D,m}_{t_k}))\p(I_{t_k}=j)$ and $\p(I_{t_k}=j)= \Lambda_j$ we obtain $p_j=\p(\ov{X}_{t_k} \in D(\ov{X}^{D,m}_{t_k}))\Lambda_j$ then  
	\begin{align}\label{rem3}
		p(t_k,R,\delta)\Lambda_j\le p_j \le \Lambda_j.
	\end{align}

On $\mathcal{M}_{k,j}^{\ov{X}_{t_k}^{D,m}} \neq \emptyset$, we have $\hat{\lambda}^{\ov{X}_{t_k}^{D,m}}_{k,j}(U^q)-\hat{\lambda}^{M,\ov{X}_{t_k}^{D,m}}_{k,j}((U^q)_q)=\frac{{e}_j}{p_j}-\frac{\hat{e}_j}{\hat{p}_j}$ and
\begin{align*}
	\left|\hat{\lambda}^{\ov{X}_{t_k}^{D,m}}_{k,j}(U^q)-\hat{\lambda}^{M,\ov{X}_{t_k}^{D,m}}_{k,j}((U^q)_q)\right|&\le 2L \ind_{\frac{|\hat{p}_j-\e(\hat{p}_j)|}{p_j}> \frac{1}{2}}+\left|\frac{e_j}{p_j}- \frac{\hat{e}_j}{\hat{p}_j}\right | \ind_{\frac{|\hat{p}_j-\e(\hat{p}_j)|}{p_j}\le \frac{1}{2}}.
\end{align*}

 \begin{align*}
	\e \left(\left|\hat{\lambda}^{\ov{X}_{t_k}^{D,m}}_{k,j}(U^q)-\hat{\lambda}^{M,\ov{X}_{t_k}^{D,m}}_{k,j}((U^q)_q)\right|^2 \ind_{\mathcal{M}_{k,j}^{\ov{X}_{t_k}^{D,m}} \neq \emptyset}\right) \le & 8L^2 \p(|\hat{p}_j-\e(\hat{p}_j)|> \frac{p_j}{2})\\
	&+2 \e\left( \left|\frac{e_j}{p_j}- \frac{\hat{e}_j}{\hat{p}_j}\right |^2 \ind_{\frac{|\hat{p}_j-\e(\hat{p}_j)|}{p_j}\le \frac{1}{2}} \ind_{\mathcal{M}_{k,j}^{\ov{X}_{t_k}^{D,m}} \neq \emptyset}\right).
\end{align*}
Let us bound the first term of the r.h.s.
\begin{align*}
	\p(|\hat{p}_j-\e(\hat{p}_j)|> \frac{p_j}{2})\le \frac{4}{p_j^2}\mathbb{V}(\hat{p}_j).
\end{align*}
Moreover, using the following decomposition of $\hat{p}_j$
\begin{align}\label{eq19}
\hat{p}_j = \frac{1}{M}\sum_{ q \neq m} \ind_{\ov{X}^{D, q}_{t_k} \in 
D(\ov{X}_{t_k}^{D,m} )}\ind_{I_{t_k}^q = j } +  \frac{1}{M} \ind_{I_{t_k}^m = j },
\end{align}
where the first term in the r.h.s. is the sum of $M-1$ i.i.d random variables having the Bernoulli law with parameter $ p_j$ whereas the random variable $\ind_{I_{t_k}^m = j }$ follows 
 the Bernoulli law with parameter $\Lambda_j $, and relying on Equation \eqref{rem3}, 
 we obtain
$\mathbb{V}(\hat{p}_j)\le \frac{2}{M}p_j+\frac{2}{M^2}\Lambda_j$
and then

\begin{align}\label{eq21}
\p(|\hat{p}_j-\e(\hat{p}_j)|> \frac{p_j}{2})& \le \frac{8}{M}\frac{1}{p_j}+\frac{8}{M^2}\frac{1}{\Lambda_j p(t_k,R,\delta)^2}\notag\\
&\le \frac{8}{\Lambda_j p(t_k,R,\delta)}\left(\frac{1}{M}+\frac{1}{M^2p(t_k,R,\delta)}\right).
\end{align}

For the second term we have $\frac{e_j}{p_j}-\frac{\hat{e}_j}{\hat{p}_j}=\frac{e_j}{p_j} \frac{\hat{p}_j-p_j}{\hat{p}_j}+\frac{e_j-\hat{e}_j}{\hat{p}_j}$, then 
$\left |\frac{e_j}{p_j}- \frac{\hat{e}_j}{\hat{p}_j}\right | \le L\frac{|\hat{p}_j-p_j|}{\hat{p}_j}+\frac{|e_j-\hat{e}_j|}{\hat{p}_j}$. Since by Eqation \eqref{rem3}
$$
\e(\hat{p}_j)=p_j+\frac{1}{M}\left(\Lambda_j-p_j\right)\ge p_j,
$$
on the set $\frac{|\hat{p}_j-\e(\hat{p}_j)|}{p_j}\le \frac{1}{2}$ we claim that
\begin{align} 
  p_j - \hat{p}_j \le \e(\hat{p}_j) -\hat{p}_j \le |\hat{p}_j-\e(\hat{p}_j)| \le \frac{p_j}{2}
\end{align}
from which we get $\frac{p_j}{2} \le \hat{p}_j$.
 We thus have $\left |\frac{e_j}{p_j}- \frac{\hat{e}_j}{\hat{p}_j}\right | \le \frac{2L}{{p}_j}|\hat{p}_j-p_j|+\frac{2}{{p}_j}|e_j-\hat{e}_j|$. 
\begin{align*}
	\e\left( \left| \frac{\hat{e}_j}{\hat{p}_j}-\frac{e_j}{p_j}\right |^2 \ind_{\frac{|\hat{p}_j-p_j|}{p_j}\le \frac{1}{2}} \ind_{\mathcal{M}_{k,j}^{\ov{X}_{t_k}^{D,m}} \neq \emptyset}\right) \le \frac{8L^2}{p_j^2}\e((\hat{p}_j-p_j)^2)+\frac{8}{p_j^2}\e((\hat{e}_j-{e}_j)^2).
\end{align*}
We have

\begin{align*}
	\e((\hat{p}_j-p_j)^2)&=\var(\hat{p}_j)+({p}_j-\e(\hat{p}_j))^2=\var(\hat{p}_j)+\frac{1}{M^2}(\Lambda_j-p_j)^2\le \frac{2}{M}p_j+\frac{3}{M^2} \Lambda_j,\\
	\e((\hat{e}_j-e_j)^2)&=\var(\hat{e}_j)+({e}_j-\e(\hat{e}_j))^2=\var(\hat{e}_j)+\frac{L^2}{M^2}\Lambda_j^2\le L^2\left( \frac{2}{M}p_j+\frac{3}{M^2} \Lambda_j\right).
\end{align*}
To bound $\var(\hat{e}_j)$ we decompose $\hat{e}_j$ like $\hat{p}_j$ (see \eqref{eq19}). We get 
$$\var(\hat{e}_j)\le \frac{2}{M}\var(U \ind_{\ov{X}^D_{t_k} \in D(\ov{X}_{t_k}^{D,m})}\ind_{I_{t_k}=j}) +\frac{2}{M^2}\var(U\ind_{I_{t_k}=j}).$$
 Since $U$ is bounded, we get $\var(\hat{e}_j)\le 2L^2(\frac{p_j}{M}+\frac{\Lambda_j}{M^2})$.\\

This yields

\begin{align}\label{eq20}
	\e\left( \left| \frac{\hat{e}_j}{\hat{p}_j}-\frac{e_j}{p_j}\right|^2 \ind_{\frac{|\hat{p}_j-p_j|}{p_j}\le \frac{1}{2}} \ind_{\mathcal{M}_{k,j}^{\ov{X}_{t_k}^{D,m}} \neq \emptyset}\right)& \le \frac{16L^2}{p_j^2}\left(\frac{2}{M}p_j+\frac{3}{ M^2}\Lambda_j \right) \le 48L^2\left(\frac{1}{M p_j}+ \frac{1}{M^2 \Lambda_j p(t_k,R,\delta)^2}\right)\notag\\
	&\le \frac{48L^2}{\Lambda_j p(t_k,R,\delta)}\left(\frac{1}{M}+ \frac{1}{M^2  p(t_k,R,\delta)}\right).
\end{align}

Combining \eqref{eq21} and \eqref{eq20} gives

\begin{align*}
\e\left(\max_{j \in A}\left|\hat{\lambda}^{\ov{X}_{t_k}^{D,m}}_{k,j}(U^q)-\hat{\lambda}^{M,\ov{X}_{t_k}^{D,m}}_{k,j}((U^q)_q)\right|^2\ind_{\mathcal{M}_{k,j}^{\ov{X}_{t_k}^{D,m}} \neq \emptyset}\right)&\le \sum_{j \in A}\e \left(\left|\hat{\lambda}^{\ov{X}_{t_k}^{D,m}}_{k,j}(U^q)-\hat{\lambda}^{M,\ov{X}_{t_k}^{D,m}}_{k,j}((U^q)_q)\right|^2 \ind_{\mathcal{M}_{k,j}^{\ov{X}_{t_k}^{D,m}} \neq \emptyset}\right)\\
&\le \frac{160L^2}{p(t_k,R,\delta)}\left(\frac{1}{M}+\frac{1}{M^2 p(t_k,R,\delta)}\right)\sum_{j \in A}\frac{1}{\Lambda_j}\\
	 &\le \frac{160L^2}{p(t_k,R,\delta)}\left(\frac{1}{M}+\frac{1}{M^2 p(t_k,R,\delta)}\right) \frac{(\# A)}{min_{j \in A} \Lambda_j}.
\end{align*}
\end{proof}

\begin{thm}\label{thm:erreur_v_chapeau_v_tilde}
	For all $k=0,\cdots,N$ we have
	\begin{align*}
	\|\max_{ j \in A} |\hat{v}^{D,h}_j(t_k,\ov{X}_{t_k}^{D,m})-\tilde{v}^{D,h}_j(t_k,\ov{X}_{t_k}^{D,m})\|_2 \le  \frac{C\sqrt{d}}{h} R \left(\frac{1}{p(t_k,R,\delta)}\right)^{\frac{1}{2}}\left(\frac{1}{M}+\frac{1}{M^2p(t_k,R,\delta)}\right)^{\frac{1}{2}}.
	\end{align*}
	where $C$ depends on $T$, the constants related to $f$, $g$, $c$ $b$, $\sigma$, $C_4$ and on $A$.
\end{thm}
\begin{proof}Let $E_k:=\|\max_{ j \in A} |\hat{v}^{D,h}_j(t_k,\ov{X}_{t_k}^{D,m})-\tilde{v}^{D,h}_j(t_k,\ov{X}_{t_k}^{D,m})\|_2$. Recalling \eqref{eq-dpe-h}, \eqref{eq-dpe-h-2} and the definition of $\hat{\lambda}_{k,j}^{M,x}$ we get
	\begin{align}\label{eq:E_k}
		|\hat{v}^{D,h}_i(t_k,\ov{X}_{t_k}^{D,m})&-\tilde{v}^{D,h}_i(t_k,\ov{X}_{t_k}^{D,m})|\le \max_{j \in A}|\hat{\lambda}_{k,j}^{\ov{X}_{t_k}^{D,m}}(\hat{v}^{D,h}_j(t_{k+1},\ov{X}^D_{t_{k+1}}))-\hat{\lambda}_{k,j}^{M,\ov{X}_{t_k}^{D,m}}(\tilde{v}^{D,h}_j(t_{k+1},\ov{X}^{D,q}_{t_{k+1}})_q)|\notag \\
		&\le \max_{j \in A}|\hat{\lambda}_{k,j}^{\ov{X}_{t_k}^{D,m}}(\hat{v}^{D,h}_j(t_{k+1},\ov{X}^D_{t_{k+1}}))|\ind_{\mathcal{M}_{k,j}^{\ov{X}_{t_k}^{D,m}}=\emptyset} \\
		&+ \max_{j \in A}|\hat{\lambda}_{k,j}^{\ov{X}_{t_k}^{D,m}}(\hat{v}^{D,h}_j(t_{k+1},\ov{X}^D_{t_{k+1}}))-\hat{\lambda}_{k,j}^{M,\ov{X}_{t_k}^{D,m}}((\hat{v}^{D,h}_j(t_{k+1},\ov{X}^{D,q}_{t_{k+1}}))_q)|\ind_{\mathcal{M}_{k,j}^{\ov{X}_{t_k}^{D,m}} \neq \emptyset} \notag \\
		&+\max_{j \in A}|\hat{\lambda}_{k,j}^{M,\ov{X}_{t_k}^{D,m}}(\hat{v}^{D,h}_j(t_{k+1},\ov{X}^{D,q}_{t_{k+1}})_q)-\hat{\lambda}_{k,j}^{M,\ov{X}_{t_k}^{D,m}}(\tilde{v}^{D,h}_j(t_{k+1},\ov{X}^{D,q}_{t_{k+1}})_q)|\ind_{\mathcal{M}_{k,j}^{\ov{X}_{t_k}^{D,m}} \neq \emptyset}.\notag
	\end{align}

Let $A_0(x,k,j):=\hat{\lambda}_{k,j}^{x}(\hat{v}^{D,h}_j(t_{k+1},\ov{X}^D_{t_{k+1}}))\ind_{\mathcal{M}_{k,j}^{x}=\emptyset}$.
We have 
\begin{align*}
	A_0(x,k,j)&=\e(\hat{v}^{D,h}_j(t_{k+1},\ov{X}^D_{t_{k+1}})| \overline{X}^{D,\theta_{t_{k-1}}}_{t_k} \in D(x),I_{t_k}=j)\ind_{\mathcal{M}_{k,j}^{x}=\emptyset}.\\
\end{align*}





On $\mathcal{M}_{k,j}^{x}=\emptyset$ we have $\hat{p}_j=0$, then using \eqref{eq21}

\begin{align*}
	|A_0(\ov{X}_{t_k}^{D,m},k,j)|^2&\le \e(|\hat{v}^{D,h}_j(t_{k+1},\ov{X}^D_{t_{k+1}})|^2| \overline{X}^{D,\theta_{t_{k-1}}}_{t_k} \in D(\ov{X}_{t_k}^{D,m}),I_{t_k}=j)\ind_{\frac{|\hat{p}_j-\e(\hat{p}_j)|}{p_j}> \frac{1}{2}},\\
	\e |A_0(\ov{X}_{t_k}^{D,m},k,j)|^2&\le C d R^2\p\left( \frac{|\hat{p}_j-\e(\hat{p}_j)|}{p_j}> \frac{1}{2}\right)\le C d \frac{R^2}{\Lambda_j p(t_k,R,\delta)}\left(\frac{1}{M}+\frac{1}{M^2p(t_k,R,\delta)}\right).
\end{align*}
 Since $\|\max_{j \in A}|A_0(\ov{X}_{t_k}^{D,m},k,j)|\|_2 \le \sum_{j \in A} \| A_0(\ov{X}_{t_k}^{D,m},k,j)|\|_2$ we obtain 
$$\|\max_{j \in A}|A_0(\ov{X}_{t_k}^{D,m},k,j)|\|_2\le C\sqrt{d}\frac{R(\# A)}{\min_j \Lambda_j p(t_k,R,\delta)^{\frac{1}{2}}}\left(\frac{1}{M}+\frac{1}{M^2p(t_k,R,\delta)}\right)^{\frac{1}{2}} .$$

Let $A_1(x,k,j):=\left(\hat{\lambda}_{k,j}^{x}(\hat{v}^{D,h}_j(t_{k+1},\ov{X}^D_{t_{k+1}}))-\hat{\lambda}_{k,j}^{M,x}((\hat{v}^{D,h}_j(t_{k+1},\ov{X}^{D,q}_{t_{k+1}}))_q)\right)\ind_{\mathcal{M}_{k,j}^{x} \neq \emptyset}.$
 Thanks to Lemma \ref{lem:bound_chapeau_v_Dh},  $|\hat{v}^{D,h}_j(t_{k+1},\ov{X}^q_{t_{k+1}})| \le C\sqrt{d} R$ and thus, we can bound \\ $\|\max_{j \in A} |A_1(\ov{X}_{t_k}^{D,m},k,j)\|_2$ by using Lemma \ref{lem:max_lambda_chapeau}:
 \begin{align*}
	\|\max_{j \in A} |A_1(\ov{X}_{t_k}^{D,m},k,j)\|_2 \le C\sqrt{d} R \left(\frac{(\# A)}{\min_j \Lambda_j p(t_k,R,\delta)}\right)^{\frac{1}{2}}\left(\frac{1}{M}+\frac{1}{M^2p(t_k,R,\delta)}\right)^{\frac{1}{2}}.
 \end{align*}

	Let $A_2(x,k,j):=\left(\hat{\lambda}_{k,j}^{M,x}((\hat{v}^{D,h}_j(t_{k+1},\ov{X}^{D,q}_{t_{k+1}}))_q)-\hat{\lambda}_{k,j}^{M,x}((\tilde{v}^{D,h}_j(t_{k+1},\ov{X}^{D,q}_{t_{k+1}}))_q)\right)\ind_{\mathcal{M}_{k,j}^{x} \neq \emptyset}$.
	 On $\mathcal{M}_{k,j}^{x} \neq \emptyset$ we have 
	\begin{align*}
		A_2(x,k,j)&=\frac{\frac{1}{M}\sum_{q=1}^M (\hat{v}^{D,h}_j(t_{k+1},\ov{X}^{D,q}_{t_{k+1}})-\tilde{v}^{D,h}_j(t_{k+1},\ov{X}^{D,q}_{t_{k+1}})) \ind_{\ov{X}^{D,q}_{t_k} \in D(x)}\ind_{I^q_{t_k}=j}}{\frac{1}{M}\sum_{q=1}^M \ind_{\ov{X}^{D,q}_{t_k} \in D(x)}\ind_{I^q_{t_k}=j}},\\
		&=\frac{1}{M_{k,j}^{x}}\sum_{q \in \mathcal{M}_{k,j}^{x}} (\hat{v}^{D,h}_j(t_{k+1},\overline{X}^{D,q}_{t_{k+1}})-\tilde{v}^{D,h}_j(t_{k+1},\overline{X}^{D,q}_{t_{k+1}}))
	\end{align*}
	Let $\Delta v^{D,h}_j:= \hat{v}^{D,h}_j-\tilde{v}^{D,h}_j$. On $\mathcal{M}_{k,j}^{x} \neq \emptyset$ we have 
	\begin{align*}
		A_2(x,k,j)= &\frac{1}{M_{k,j}^{x}}\sum_{q \in \mathcal{M}_{k,j}^{x}}\left(\Delta v^{D,h}_j(t_{k+1},\overline{X}^{D,q}_{t_{k+1}})-\e(\Delta v^{D,h}_j(t_{k+1},\overline{Y}^{x,j}_{t_{k+1}}))\right)+\e(\Delta v^{D,h}_j(t_{k+1},\overline{Y}^{x,j}_{t_{k+1}}))\\
		&:= A_{21}(x,k,j)+A_{22}(x,k,j)
	\end{align*}
	where $\overline{Y}^{x,j}_{t_{k+1}}$ has the law of $\overline{X}^{D}_{t_{k+1}}$ conditionally on the event $\{\ov{X}^D_{t_k}\in D(x),I_{t_k}=j\}$.
	Then $A_2(x,k,j)=(A_{21}(x,k,j)+A_{22}(x,k,j))\ind_{\mathcal{M}_{k,j}^{x} \neq \emptyset}$
	\begin{align*}
	\|\max_{j \in A}A_2(\ov{X}_{t_k}^{D,m},k,j)\|_2  \le &  \|\max_{j \in A} A_{21}(\ov{X}_{t_k}^{D,m},k,j)\ind_{\mathcal{M}_{k,j}^{\ov{X}_{t_k}^{D,m}} \neq \emptyset}\|_2+  \|\max_{j \in A} A_{22}(\ov{X}_{t_k}^{D,m},k,j)\|_2 \\
\end{align*}
Let us first bound $\|\max_{j \in A} A_{21}(\ov{X}_{t_k}^{D,m},k,j)\ind_{\mathcal{M}_{k,j}^{\ov{X}_{t_k}^{m}} \neq \emptyset}\|_2$.
 With the notations of Lemma \ref{lem:max_lambda_chapeau}, we have
$A_{21}(x,k,j)=\frac{1}{\hat{p}_j}\hat{a}_j$ with 
\begin{align*}\hat{a}_j=\frac{1}{M}\sum_{q=1}^M\left(\Delta v^{D,h}_j(t_{k+1},\overline{X}^{D,q}_{t_{k+1}})\ind_{\ov{X}^{D,q}_{t_k} \in D(x)}\ind_{I^q_{t_k}=j}-\e(\Delta v^{D,h}_j(t_{k+1},\overline{Y}^{x,j}_{t_{k+1}}))\ind_{\ov{X}^{D,q}_{t_k} \in D(x)}\ind_{I^q_{t_k}=j}\right)
\end{align*}

and $a_j=\e(\hat{a}_j)=0$. Since $|\Delta v^{D,h}_j(t_{k+1},\ov{X}^{D,q}_{t_{k+1}})|$ is bounded by $C \sqrt{d}R$ (see Lemmas \ref{lem:bound_chapeau_v_Dh} and \ref{lem:bound_tilde_v_Dh}), we bound $A_{21}(x,k,j)$ as we did for $A_1$, i.e. by applying Lemma \ref{lem:max_lambda_chapeau}.\\

\begin{align*}
	\|\max_{j \in A} A_{22}(\ov{X}_{t_k}^{D,m},k,j)\|^2_2&=\e\left(\left(\max_{j \in A} \e(\Delta v^{D,h}_j(t_{k+1},\overline{Y}^{\ov{X}^{D,m}_{t_k},j}_{t_{k+1}}))\right)^2 \right)\\
	&=\e\left(\left(\max_{j \in A} \e(\Delta v^{D,h}_j(t_{k+1},\overline{X}^{D}_{t_{k+1}})|\overline{X}^{D}_{t_{k}}\in D(x),I_{t_k}=j)\right)^2 \right)\\
&\le \e \left(\e(\max_{j \in A} |\Delta v^{D,h}_j(t_{k+1},\overline{Y}^{\ov{X}^{D,m}_{t_k},j}_{t_{k+1}})|^2 )\right) =E_{k+1}^2.\\
\end{align*}
From \eqref{eq:E_k} we get 
$$E_k \le C \sqrt{d} R \left(\frac{1}{p(t_k,R,\delta)}\right)^{\frac{1}{2}}\left(\frac{1}{M}+\frac{1}{M^2p(t_k,R,\delta)}\right)^{\frac{1}{2}} + E_{k+1}.$$
Since $E_N=0$, we get the result.
\end{proof}

\begin{thm}
	\label{thm:erreur_Ychapeau_Ytilde}
  Let us assume \ref{hyp:b_sigma} and \ref{hyp:f-g-cout}. For all $k \in \{0,\cdots,N\}$, for all $m \in \{1,\cdots,M\}$, we have
  \begin{align*}
	\e|\hat{Y}^{D,m}_{t_k}-\tilde{Y}^{D,m}_{t_k}|^2 \le C d\frac{R^2}{h^2p(t_k,R,\delta)}\left(\frac{1}{M}+\frac{1}{M^2p(t_k,R,\delta)}\right),
  \end{align*}
  where $C$ depends on $T$ and on the constants related to $f,g,b,\sigma,c$ and on $A$.
\end{thm}

\begin{proof}
	\begin{align*}
	\e|\hat{Y}^{D,m}_{t_k}-\tilde{Y}^{D,m}_{t_k}|^2 & = \e (|\hat{v}^{D,h}_{I^m_{t_{k-1}}}(t_k,\ov{X}_{t_k}^{D,m})-\tilde{v}^{D,h}_{I^m_{t_{k-1}}}(t_k,\ov{X}_{t_k}^{D,m})|^2)\\
	&\le \e(\max_{j \in A}|\hat{v}^{D,h}_j(t_k,\ov{X}_{t_k}^{D,m})-\tilde{v}^{D,h}_j(t_k,\ov{X}_{t_k}^{D,m})|^2).
  \end{align*}
  We apply Theorem \ref{thm:erreur_v_chapeau_v_tilde} to end the proof.
\end{proof}

Combining Theorem \ref{thm:erreur_Y_Ybarre}, Theorem \ref{thm:erreur_Ybarre_YbarreD}, Corollary \ref{cor:erreur_YbarreD_Ychapeau} and Theorem \ref{thm:erreur_Ychapeau_Ytilde} gives 

\begin{thm}\label{main_thm}
	Let assume Assumptions \ref{hyp:b_sigma}, \ref{hyp:f-g-cout} and \ref{hyp:f-g-cout-i}. For all $k \in \{0,\cdots,N\}$ for all $m \in \{1,\cdots,M\}$ 
	\begin{align*}
		\e|Y_{t_k}^m-\tilde{Y}^{D,m}_{t_k}|^2 \le C\left((1+|x_0|^5)h\left( \log \left( \frac{2T}{h}\right) + 1\right)+\varepsilon^2+\frac{ d R^2}{h^2p(t_k,R,\delta)}\left(\frac{1}{M}+\frac{1}{M^2p(t_k,R,\delta)}\right)\right)
	\end{align*}
	where $C$ depends on $K$, $T$ and on the constants related to $b$, $\sigma$, $f$, $g$, $c$ on $A$ and on $C_4$.
\end{thm}

\begin{rem}
	If we choose $\delta \sim \varepsilon$ and $h \sim \varepsilon^{\alpha}$, with $\alpha <1$ and in the case 
$X_T=W_T=\sqrt{T}\mathcal{N}(0,1)$, since $R = \sqrt{2T \ln(\frac{2dT}{\pi \varepsilon})}$ and $p(t_k,R,\delta)\ge \frac{\delta^d \varepsilon^d}{(2d)^d T^{\frac{3d}{2}}}$ (see \cite[Example 3.2]{ACLP14}), we get $\e|Y_{t_k}^m-\tilde{Y}^{D_m}_{t_k}|^2 \le C (-\varepsilon^{\alpha}\ln (\varepsilon)+\varepsilon^2-\frac{\ln(\varepsilon)}{\varepsilon^{2(\alpha+d)}}\frac{1}{M}\left(1+\frac{1}{M\varepsilon^{2d}}\right))$ 

If we choose $M\sim \frac{1}{\varepsilon^{2(d+1)}}$ and $\alpha \sim \frac{2}{3}$ we get $\e|Y_{t_k}^m-\tilde{Y}^{D_m}_{t_k}|^2 \le C (-\varepsilon^{\frac{2}{3}}\ln (\varepsilon))$ where $C$ depends also on $d$.\\
\end{rem}

\begin{rem}
	The use of quantization techniques (see \cite{PPP04} among others) would have enabled to get a tractable formula for $p(t_k,R,\delta)$. As we used an Euler scheme to simulate $X$, we do not have a precise lower bound for $p(t_k,R,\delta)$. 
\end{rem}

\section{Practical implementation and experiments}\label{sec:practical_implementation}

In this Section we describe our implementation of the approximation of $Y_0$. We propose two versions : Algorithm \ref{algo1} implements the scheme \eqref{E5}, which is inspired by \cite[Algorithm 2]{BP18}. It computes the value of $\tilde{Y}^D$ for each $m$ and each $k$. 
 Algorithm \ref{algo2} computes the realised profits associated to the dynamic programming equation and uses path recomputation to do this. It is inspired by \cite[Algorithm 1]{LTCZC_15}. 

\subsection{Description of Algorithm 1 : computation of the value function}

Algorithm 1, whose pseudo code is given in Algorithm \ref{algo1}, implements the scheme \eqref{E5}. The overall idea consists in generating samples of the paths of random controls ($I_{t_k}^m$) and controlled diffusion
$(X_{ t_k }^{m,I^m_{t_{k-1}}})$, according to the \textit{randomization} method and following the scheme \eqref{eq:eulerapprox_controlled_diff}. Each sample $(I_{t_k}^m)_{k} $ is distributed as the path of a Poisson point process with finite given intensity on $A$. \\
Those samples are then used in the Backward loop to evaluate the quantity $\m P^{M,m}_{k,j}(\hat{Y}_{t_{k+1}}^m) $ (as defined in \eqref{E5}).
$\m P^{M,m}_{k,j}(\hat{Y}_{t_{k+1}}^m) $ is an approximation of the conditional expected value of future optimal profits, which is also referred in the literature as the continuation value. $\hat{Y}_{t_{k}}^m$ represents the value function at time $t_k$. It is computed conditionally on 
$X_{t_k}$ and on the event $I_{t_k}= j$. 

\begin{algorithm}[!h]
\caption{Computation of the value function}\label{algo1}
    \begin{algorithmic}[1]
\State Input:  $(X_{t_k}^m)_k$ and $ (I_{t_k}^m)_k$ $M$ i.i.d simu. of $X$ (resp. $I$) 
\State Initialize 
 $\hat{Y}^m_{t_N} \longleftarrow (g(X^m_{t_N}, I^m_{t_{N-1}}))$\\
\For{$k$ from N-1 to 1}
\For{$j$ in $A$}
	\State  $$\hat{\lambda}^{M,q}_{k,j}(Y)=\arg \min_{\lambda \in \rset^K} \frac{1}{\# B_j}\sum_{q \in B_j} (\lambda \cdot p(X^q_{t_k})-\hat{Y}^q_{t_{k+1}})^2$$
	\State with $B_j=\{q \in \{1,\cdots,M\} \mbox{ s.t. }I^q_{t_k}=j\}$. 
    \State Set $$ \m P^{M,Y}_{k,j}(\cdot) = \sum_{q=1}^K  \hat{\lambda}^{M,q}_{k,j}(Y) p_{q}(\cdot) $$
    
\EndFor
\State \underline{Set} $\hat{Y}^m_{t_k}  \longleftarrow \max_{j \in A} \{ \m P^{M,Y}_{k,j}((X^q_{t_k})_q)  + f(t_k, X^m_{t_k}, j)h - c(X^m_{t_k}, I^m_{t_{k-1}}, j ) \},$ for all $m \in \{1,\cdots,M\}$ 
\EndFor
\State \underline{Step $k=0$}
\State Set $$ \m P^{M,Y}_{0,j}(\cdot) = \frac{1}{\# B^0_j}\sum_{q \in B^0_j} \hat{Y}^q_{t_1} $$
\State \underline{Set} $\displaystyle{ Y^q_{t_0}  \longleftarrow \max_{j \in A} \{ \m P^{M,Y}_{0,j}(\cdot)  + f(t_0, X^q_{t_0}, j)h - c(X^q_{t_0}, I^q_{t_0}, j ) \} },$
\State return $\texttt{mean}((\hat{Y}^q_{t_0})_q)$ which is an estimate of $Y_0$
    \end{algorithmic}
\end{algorithm}






\subsection{Description of Algorithm 2 : computation of the realised profits}

 We now describe a second algorithm (see Algorithm \ref{algo2}) based on some path recomputation methodology as described in \cite[Algorithm 1]{LTCZC_15}. We also refer to the {\it performance iteration} method described in \cite[Equation (11)]{BP18}. The idea is the following one: at each step of the backward loop and in order to avoid nested approximations of conditional expectations (as in the case of our Algorithm \ref{algo1}),
 a path recomputation step is done: more precisely, for any date $t_k$ and for any $q$ in $\{k, \cdots, N-1\}$, two new samples $(\tilde \alpha_{t_q}^m)_m$,
 $(X_{t_{q+1}}^{\tilde{\alpha}^m})_m$ are obtained with $\tilde \alpha_{t_q}^m $ satisfying
 \begin{equation}\label{optimstrat} 
	\left\{\begin{array}{l}
		\tilde \alpha_{t_q}^m = \arg \max_{j \in A}\{ f(t_q, X^{\tilde{\alpha},m}_{t_q}, j) h - c(X^{\tilde{\alpha},m}_{t_q}, \tilde{\alpha}^m_{t_{q-1}} ,j) + \m P^{M,Y}_{q,j }(X^{\tilde{\alpha},m}_{t_q}) \},\\
		X_{t_{q+1}}^{\tilde{\alpha},m} = F_{\tilde{\alpha}^m_{t_q}}^h(t_q, X^{\tilde{\alpha},m}_{t_q}, G),\\
		I_{t_{q}}^{\tilde{\alpha},m} =\tilde \alpha_{t_q}^m 
	\end{array}\right.
 \end{equation}
 where the operator $F_{i}^h$ is associated with the Euler scheme defined for any $i$ in $A$ by (\ref{euler_scheme}).\\
This is done in the spirit of Longstaff-Schwartz algorithm and such a path recomputation step is required when risk factors are endogenous (this is the case when the diffusion $X$ depends on the control).\\
In the interior forward loop (line 12), the  so-called "optimal"\footnote{Since $\tilde{\alpha}$ is measurable w.r.t. $(X^{\tilde{\alpha},m}, I^{\tilde{\alpha, m}})$, it is (a priori) not adapted to the primal filtration (in discrete time) and therefore not optimal for the primal control problem. In continuous time, this is a major drawback of the randomized method as pointed in \cite{FM20}.} strategy $\tilde{\alpha}$ 
and the controlled diffusion (following the optimal strategy) are updated at each time step (see \eqref{optimstrat}). The corresponding realised profit $S$ is computed in line 16 :
\begin{align*}
	S^m_{t_k}=g(X_{t_N}^{\tilde{\alpha},m},I_{t_{N-1}}^{\tilde{\alpha},m})+\sum_{\ell=k}^{N-1}hf(t_\ell,X_{t_\ell}^{\tilde{\alpha},m},\tilde \alpha_{t_q}^m )-c(t_\ell,X_{t_\ell}^{\tilde{\alpha},m},I_{t_{\ell-1}}^{\tilde{\alpha},m}, \tilde \alpha_{t_q}^m )
\end{align*}
where $\tilde{\alpha},X^{\tilde{\alpha}}$ and $I^{\tilde{\alpha}}$ are defined in \eqref{optimstrat}.

At step $k=0$ we average the realised profits computed on each Monte Carlo simulation. This gives us an estimate of $Y_0$.  
\\

Algorithm \ref{algo2} is more computationally expensive but also more accurate than Algorithm \ref{algo1}. Nested conditional expectations of Algorithm \ref{algo1} lead to an error propagation backward in time that have repercussions on the approximated value of $Y_0$. Algorithm \ref{algo2} is more robust to the approximation of conditional expectations since the approximation error only affects the $\arg \max$ computation in \eqref{optimstrat}.  We will indeed see in the numerical tests of the following Section that Algorithm \ref{algo2} is more accurate than Algorithm \ref{algo1}. 

\begin{algorithm}[!h]
\caption{Computation of the realised profits}\label{algo2}
\begin{algorithmic}[1]
\State Input:  $(X_{t_k}^m)_k$ and $ (I_{t_k}^m)_k$ $M$ i.i.d simu. of $X$ (resp. $I$) 
\State Initialize $S^m_{t_N} \longleftarrow (g(X^m_{t_N}, I^m_{t_{N-1}}))$\\
\For{$k$ from $N-1$ to $1$}
\For{$j$ in $A$}
	\State  $$\hat{\lambda}^{M}_{k,j}(S)=\arg \min_{\lambda \in \rset^K} \frac{1}{\# B^k_j}\sum_{q \in B^k_j} (\lambda \cdot p(X^q_{t_k})-S^q_{t_{k+1}})^2$$
	\State with $B^k_j=\{q \in \{1,\cdots,M\} \mbox{ s.t. }I^q_{t_k}=j\}$. 
    \State Set $$ \m P^{M,S}_{k,j}(\cdot) = \sum_{r=1}^K  \hat{\lambda}^{M,r}_{k,j}(S) p_{r}(\cdot) $$
    
\EndFor
\State New initialization: $\tilde{X}^m_{t_k} \longleftarrow X^m_{t_k}$; $\tilde{I}^m_{t_{k-1}} \longleftarrow I^m_{t_{k-1}}$ for all $m$.\\
\For{$q$ in $k,\cdots,N-1$}
\State Compute, for all $m$ :
$$\tilde{\alpha}(\tilde{X}^m_{t_q},\tilde{I}^m_{t_{q-1}}) = \mbox{argmax}_{j \in A} \big( \mathcal{P}^{M,S}_{q,j}(\tilde{X}^m_{t_q}) +h f(\tilde{X}^m_{t_q}, j) -c(\tilde{X}^m_{t_q},\tilde{I}^m_{t_{q-1}} , j) \big)$$
\State $\tilde{X}^m_{t_{q+1}} \longleftarrow F(\tilde{X}^m_{t_q},\tilde{\alpha}(\tilde{X}^m_{t_q},\tilde{I}^m_{t_{q-1}}), G^m ) $ (with $\mathcal{L}(G) = \mathcal{N}(0,1)$) 
\State $\tilde{I}^m_{t_q} =
  \tilde{\alpha}(\tilde{X}^m_{t_q},\tilde{I}^m_{t_{q-1}}) $
\State Update $ S^m_{t_k} \longleftarrow S^m_{t_k}+ h f(\tilde{X}^m_{t_q},\tilde{I}^m_{t_q}) -c(\tilde{X}^m_{t_q},\tilde{I}^m_{t_{q-1}} , \tilde{I}^m_{t_q}) $
\EndFor
\State $ S^m_{t_k} \longleftarrow S^m_{t_k}+ g(\tilde{X}^m_{t_N}, \tilde{I}^m_{t_{N-1}})$ \\
\EndFor
\State Step $k=0$
\State Set $$ \m P^{M,S}_{0,j}(\cdot) = \frac{1}{\# B^0_j}\sum_{q \in B^0_j} S^q_{t_1} $$
\State Compute, for all $m$: 
$$\tilde{\alpha}(X^m_{t_0},I^m_{t_0}) = \mbox{argmax}_{j \in A} \big( \mathcal{P}^{M,S}_{0,j}(\cdot) +h f(X^m_{t_0}, j) -c(X^m_{t_0},I^m_{t_0} , j) \big)$$
\State Update $ S^m_{t_0} \longleftarrow h f({X}^m_{t_0},\tilde{\alpha}(X^m_{t_0},I^m_{t_0})) -c({X}^m_{t_0},{I}^m_{t_0} , \tilde{\alpha}(X^m_{t_0},I^m_{t_0})) $
\State $\tilde{X}^m_{t_1} \longleftarrow F({X}^m_{t_0},\tilde{\alpha}({X}^m_{t_0},I^m_{t_0}), G^m ) $ (with $\mathcal{L}(G) = \mathcal{N}(0,1)$) 
\State $\tilde{I}^m_{t_0} =
  \tilde{\alpha}({X}^m_{t_0},{I}^m_{t_{0}}) $
\State for $q=1,\cdots,N-1$ and $k=0$ execute lines 13 to 18
\State return $\texttt{mean}((S^m_{t_0})_m)$ which is an estimate of $Y_0$
\end{algorithmic}
\end{algorithm}

\subsection{Numerical tests}
$  \\ $ We provide the results of numerical tests implemented on the model described in the book \cite{Pham09} and the paper \cite{LyVP07}.
 The interested reader is referred to Chapter 5 in \cite{Pham09} where the problem is solved explicitly: the author provides both the value functions $(t,x) \mapsto v^{i}(t,x)$ in each regime ($i= 1,2$) and the associate switching regions. \\
The triple of data ($f, g, c$) of the optimal switching problem with two regimes we consider is defined as follows
$$ \displaystyle{ g(x, i)= e^{-1} v(x, i) ; \;\; f(t, i, x) = e^{-t} \sqrt{x} ; \;\; c(t,i,j) = 0.5 e^{-t}\mathbf{1}_{i \neq j}. } $$
Contrary to \cite{Pham09} which studies the infinite horizon case, we consider the problem in the finite horizon setting (with $T=1$) which implies the presence of discounting terms in the data.
 The specific structure of the data of our problem is also justified by the dynamic programming principle (we refer to formula (5.29), p.110 in \cite{Pham09})
\begin{equation}\label{eq:DPP}
 v(x,i) = \sup_{ \alpha=(\eta_n,\beta_n) \in \mathcal{A}_i} \mathbb{E}\left( \int_{0}^{\theta} e^{-t} f( X_t^{x,i}, \alpha_t)dt -\sum_{ n\ge 1} e^{- \eta_n } g_{\beta_{n-1}, \beta_n} + e^{-\theta } v(X_{\theta}^{x,i}, \alpha_{\theta})  \right)
 \end{equation}
for all stopping time $\theta$.
 Referring to Section 5.3.5 in \cite{Pham09}, the explicit solution $(v(x,i))_{i=1,2}$ in this two-regime case is known which allows us to obtain and plot the numerical error of our implemented schemes. For each following graph the fixed value of $x_0$ is $25$. We made this choice to emphasize the difference between the two algorithms. Indeed, the larger $x_0$ is, the greater the difference in error.

\begin{figure}[h!]
\includegraphics[width=.49\linewidth]{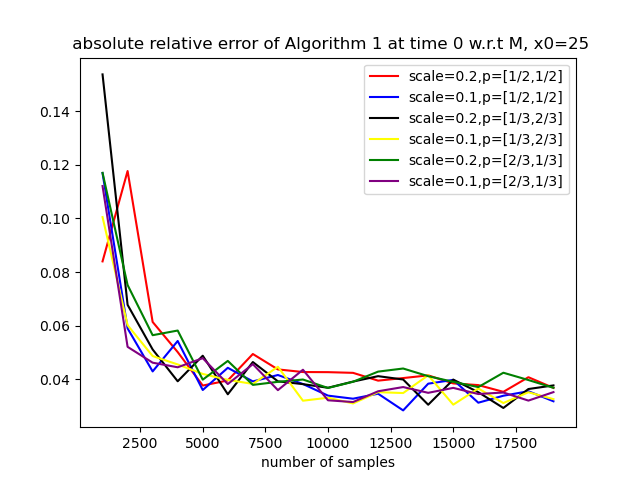}\hfill
\includegraphics[width=.49\linewidth]{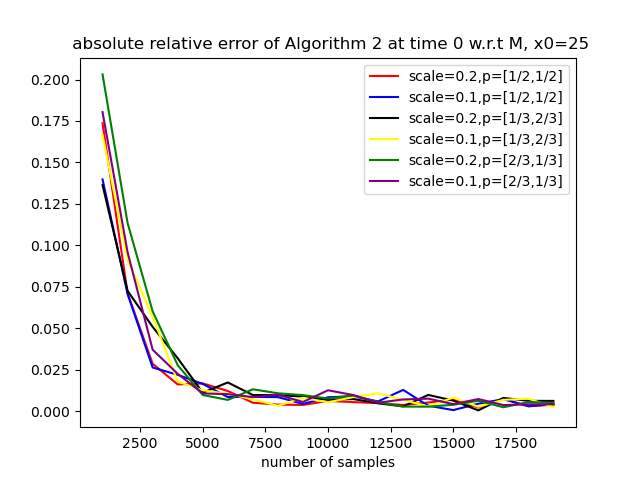}
\caption{Evolution in $M$ for both algorithms and different values of $I$}\label{fig1}
\end{figure}

 Figure \ref{fig1} studies the evolution in $M$ of Algorithms \ref{algo1} and \ref{algo2} when $x_0=25$, $N=20$ and for different values of $I$, defined by \eqref{eq-I}. We consider different parameters for the scale of the exponential law representing the jump times $(\tau_n)_n$ (parameter lambda) and different laws for the marks $(\xi_n)_n$ (parameter $p$). We notice that the law of $I$ (neither the scale nor the law of the marks) does not impact so much the convergence in $M$.

\begin{figure}[h!]
\includegraphics[width=.49\linewidth]{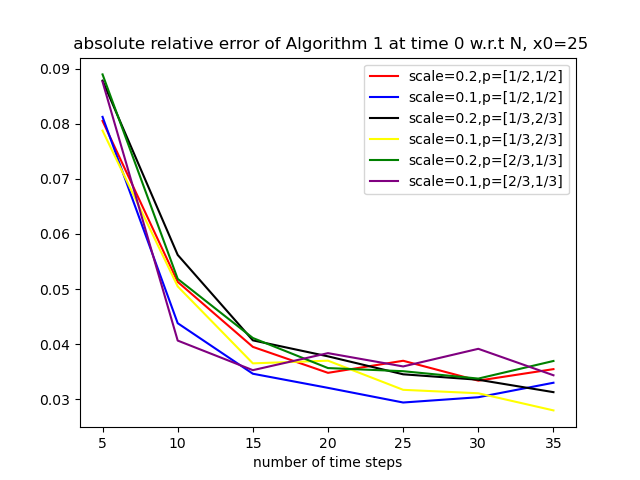}\hfill
\includegraphics[width=.49\linewidth]{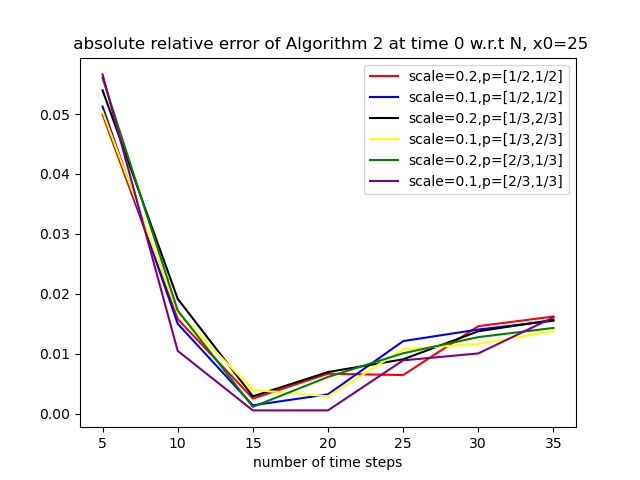}
\caption{Evolution in $N$ for both algorithms and different values of $I$}\label{fig2}
\end{figure}

Figure \ref{fig2} studies the evolution in $N$ of Algorithms \ref{algo1} and \ref{algo2} when $x_0=25$, $M=20000$ and for different values of $I$, defined by \eqref{eq-I}. We notice that the best choice for the law of $I$ is scale=$0.1$ and $p=[1/2,1/2]$ in case of Algorithm \ref{algo1} and scale=$0.1$ and $p=[2/3,1/3]$ in case of Algorithm \ref{algo2}.

\begin{figure}[h!]
\includegraphics[width=.49\linewidth]{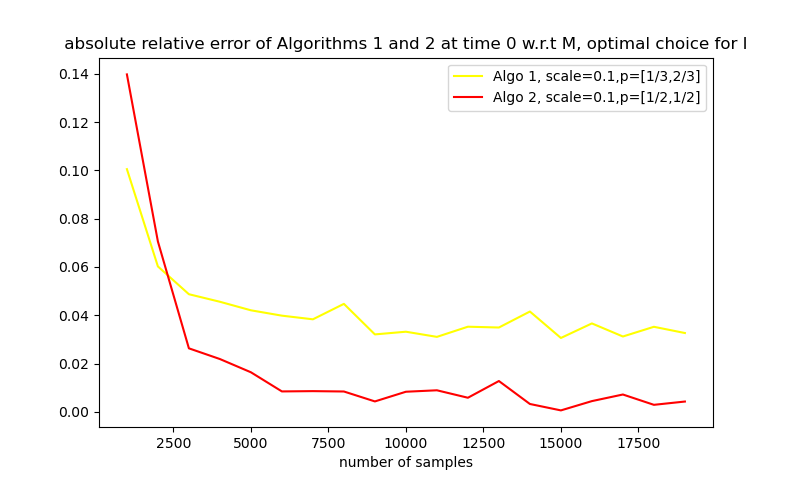}\hfill
\includegraphics[width=.49\linewidth]{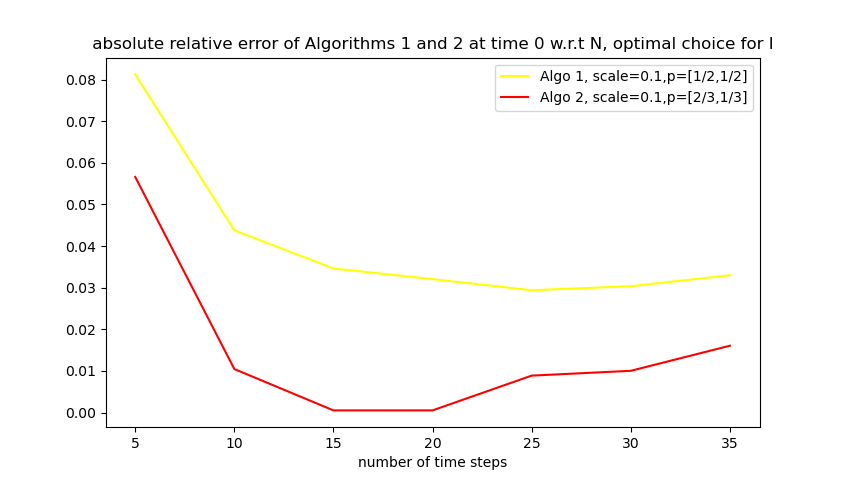}
\caption{Evolution in $M$ (left) and in $N$ (right) for both algorithms and optimal values of $I$}\label{fig3}
\end{figure}

 Figure \ref{fig3} on the left (resp. on the right) plots the evolution in $M$ (resp. in $N$) of Algorithms \ref{algo1} and \ref{algo2} when $x_0=25$, $N=20$ (resp. $M=20 000$) and for the best choice for the law of $I$ (i.e. scale=$0.1$ and $p=[1/2,1/2]$ for Algorithm \ref{algo1} and scale=$0.1$ and $p=[2/3,1/3]$ for Algorithm \ref{algo2}). We notice that Algorithm \ref{algo2} outperforms Algorithm \ref{algo1} regardless of the algorithm used.

\section{Perspectives}
One possible follow-up to this article would be to consider numerical schemes of the randomized BSDE when the driver $f$ depends on $Y$ or even on $Z$ and $U$. This would require to check that the two martingale components adequately converge. The numerical scheme would also contain the approximation of $Z$ and $U$ and the error approximation of these processes should be studied. This is left for future research. \\

\bibliographystyle{amsplain}

\bibliography{ref}

\providecommand{\bysame}{\leavevmode\hbox to3em{\hrulefill}\thinspace}
\providecommand{\MR}{\relax\ifhmode\unskip\space\fi MR }
\providecommand{\MRhref}[2]{%
  \href{http://www.ams.org/mathscinet-getitem?mr=#1}{#2}
}
\providecommand{\href}[2]{#2}
\begin{thebibliography}{10}

\bibitem{AAO26}
M.~Andersson, B.~Avelin, and M.~Olofsson, \emph{{On the Effectiveness of Classical Regression Methods for Optimal Switching Problems}}, 2026.

\bibitem{ADPS_09}
A.~Arnarsson, B.~Djehiche, M.~Poghosyan, and H.~Shahgholian, \emph{{A PDE approach to regularity of solutions to finite horizon optimal switching problems}}, Nonlinear Analysis, Series A: Theory, Methods and Applications (2009), 6054--6067.

\bibitem{ACLP14}
R.~Aïd, L.~Campi, N.~Langrené, and H.~Pham, \emph{{A Probabilistic Numerical Method for Optimal Multiple Switching Problems in High Dimension}}, SIAM Journal on Financial Mathematics \textbf{5} (2014), no.~1, 191--231.

\bibitem{BP18}
A.~Balata and J.~Palczewski, \emph{{Regress-Later Monte Carlo for Optimal Inventory Control with applications in energy}}, https://arxiv.org/abs/1703.06461, 2018.

\bibitem{BCFP_18}
E.~Bandini, A.~Cosso, M.~Fuhrman, and H.~Pham, \emph{Backward {SDE}s for optimal control of partially observed path-dependent stochastic systems: A control randomization approach}, Ann. Appl. Probab. \textbf{28} (2018), no.~3, 1634--1678.

\bibitem{BCN23}
E.~Bayraktar, A.~Cohen, and A.~Nellis, \emph{{A Neural Network Approach to High-Dimensional Optimal Switching Problems with Jumps in Energy Markets}}, SIAM Journal on Financial Mathematics \textbf{14} (2023), no.~4, 1028--1061.

\bibitem{BCP14}
E.~Bayraktar, A.~Cosso, and H.~Pham, \emph{{Robust Feedback Switching Control: Dynamic Programming and Viscosity Solutions}}, SIAM J. Control. Optim. \textbf{54} (2014), 2594--2628.

\bibitem{BS_85}
M.~Brennan and E.S. Schwarz, \emph{Evaluating natural resource investment}, J. Business \textbf{58} (1985), 135--137.

\bibitem{BG97}
M.~Broadie and P.~Glasserman, \emph{{Pricing American-style securities using simulation}}, Journal of Economic Dynamics and Control \textbf{21} (1997), 1323--1352.

\bibitem{CL08}
R.~Carmona and M.~Ludkovski, \emph{{Pricing Asset Scheduling Flexibility using Optimal Switching}}, Applied Mathematical Finance \textbf{15} (2008), no.~5-6, 405--447.

\bibitem{CL10}
\bysame, \emph{Valuation of energy storage: an optimal switching approach}, Quantitative Finance \textbf{10} (2010), 359 -- 374.

\bibitem{Car96}
J.~Carriere, \emph{Valuation of the early-exercise price for options using simulations and nonparametric regression}, Insurance: mathematics and Economics \textbf{19} (1996), 19--30.

\bibitem{CEK12}
J.F. Chassagneux, R.~Elie, and I.~Kharroubi, \emph{{Discrete-time approximation of multidimensional BSDEs with oblique reflections}}, Annals of Applied Probability \textbf{22} (2012), 971--1007.

\bibitem{DPW25}
R.~Denkert, H.~Pham, and X.~Warin, \emph{{Control Randomisation Approach for Policy Gradient and Application to Reinforcement Learning in Optimal Switching}}, Applied Mathematics \& Optimization \textbf{91} (2025), no.~1, 1--33.

\bibitem{DHP_09}
B.~Djehiche, S.~Hamad\`{e}ne, and A.~Popier, \emph{A finite horizon {O}ptimal {M}ultiple {S}witching {P}roblem}, SIAM Journal on Control and Optimization \textbf{48} (2009), no.~4, 2751--2770.

\bibitem{EL-A.10}
B.~El~Asri, \emph{Optimal multi-modes switching problem in infinite horizon}, Stochastic and dynamics \textbf{10} (2010), no.~2, 231--261.

\bibitem{EL-A.13}
\bysame, \emph{Stochastic optimal multi-modes switching with a viscosity solution approach}, Stochastic Processes and their Applications \textbf{123} (2013), no.~2, 579--602.

\bibitem{EAHM25}
B.~El~Asri, S.~Hamadène, and S.~Mazid, \emph{{Stochastic Optimal Switching Problem with Non Signed Switching Payments}}, Appl. Math. Optim. \textbf{92} (2025), no.~3, 1--29.

\bibitem{EK_10}
R.~Elie and I.~Kharroubi, \emph{{Probabilistic Representation and Approximation for Coupled Systems of Variational Inequalities}}, Statistics and Probability Letters \textbf{80} (2010), no.~17-18, 1388--1396.

\bibitem{EK_14b}
\bysame, \emph{{Adding constraints to BSDEs with jumps: an alternative to multidimensional reflections}}, ESAIM: PS \textbf{18} (2014), 233--250.

\bibitem{EK_14a}
\bysame, \emph{{BSDE representations for optimal switching problems with controlled volatility}}, Stochastics and Dynamics \textbf{14} (2014), no.~3, 1450003, 15. \MR{3213188}

\bibitem{FM20}
M.~Fuhrman and M-A. Morlais, \emph{{Optimal switching problems with an infinite set of modes: An approach by randomization and constrained backward {SDE}s}}, Stochastic Processes and their Applications \textbf{130} (2020), no.~5, 3120--3153.

\bibitem{Fuhrman25}
Marco Fuhrman, \emph{The randomization method in stochastic optimal control}, Numerical Algebra, Control and Optimization \textbf{15} (2025), no.~4, 901--976.

\bibitem{GKP12}
P.~Gassiat, I.~Kharroubi, and H.~Pham, \emph{Time discretization and quantization methods for optimal multiple switching problem}, {Stochastic Processes and their Applications} \textbf{122} (2012), no.~5, 2019--2052.

\bibitem{GLW_05}
E.~Gobet, J.-P. Lemor, and Xavier Warin, \emph{{A regression-based {M}onte {C}arlo method to solve Backward Stochastic Differential Equations}}, Ann. Appl. Probab. \textbf{15} (2005), no.~3, 2172--2202.

\bibitem{GT16}
E.~Gobet and P.~Turkedjiev, \emph{{Linear regression MDP scheme for discrete Backward Stochastic Differential Equations under general conditions}}, Mathematics of Computations \textbf{85} (2016), no.~299, 1359--1391.

\bibitem{HJ_07}
S.~Hamad\`ene and M.~Jeanblanc, \emph{{On the Starting and Stopping Problem: Application in Reversible Investments}}, Mathematics of Operations Research \textbf{32} (2007), no.~1, 182--192.

\bibitem{HZ_10}
S.~Hamad\`ene and J.~Zhang, \emph{Switching problem and related system of reflected backward {SDE}s}, Stochastic Processes and their Applications \textbf{120} (2010), no.~4, 403--426.

\bibitem{HM_13}
S.~Hamadène and M-A. Morlais, \emph{{Viscosity Solutions of Systems of PDEs with Inter-Connected Obstacles and Switching Problem}}, Applied Math. and Optim. \textbf{67} (2013), no.~2, 163--196.

\bibitem{HK04}
M.~Haugh and L.~Kogan, \emph{{Pricing American options: a duality approach}}, Operation Research \textbf{52} (2004), 258--270.

\bibitem{HT_10}
Y.~Hu and S.~Tang, \emph{Multi-dimensional {BSDE} with oblique reflection and optimal switching}, Probab. Theory Related Fields \textbf{147} (2010), 89--121.

\bibitem{IK_91}
H.~Ishii and K.~Koike, \emph{{Viscosity solutions of a system of Nonlinear second order PDE's arising in switching games}}, Functional \textbf{34} (1991), 143--155.

\bibitem{KLP_14}
I.~Kharroubi, N.~Langren{\'e}, and H.~Pham, \emph{{A numerical algorithm for fully nonlinear {HJB} equations: An approach by control randomization}}, {Monte Carlo Methods and Applications} \textbf{20} (2014), no.~2, 145--165.

\bibitem{KLP_15}
I.~Kharroubi, N.~Langren\'{e}, and H.~Pham, \emph{Discrete time approximation of fully nonlinear {HJB} equations via {BSDE}s with nonpositive jumps}, The Annals of Applied Probability \textbf{25} (2015), no.~4, 2301--2338.

\bibitem{KMPZ_10}
I.~Kharroubi, J.~Ma, H.~Pham, and J.~Zhang, \emph{Backward {SDE}s with constrained jumps and quasi-variational inequalities}, Ann. Probab. \textbf{38} (2010), no.~2, 794--840.

\bibitem{LN015}
Kai L., Kaj N., and M.~Olofsson, \emph{Optimal switching problems under partial information}, Monte Carlo Methods and Applications \textbf{21} (2015), no.~2, 91--120.

\bibitem{LTCZC_15}
N.~Langren\'e, T.~Tarnopolskaya, W.~Chen, Z.~Zhu, and M.~Cooksey, \emph{{New regression Monte Carlo methods for high-dimensional real options problems in minerals industry}}, 21st International Congress on Modelling and Simulation, MODSIM 2015, 2015.

\bibitem{LS01}
F.~Longstaff and E.~Schwartz, \emph{{Valuing American options by simulation: a simple least-squares approach}}, The Review of Financial Studies \textbf{14} (2001), 113--147.

\bibitem{LM_20}
M.~Ludkovski and A.~Maheshwari, \emph{Simulation methods for stochastic storage problems: a statistical learning perspective}, Energy systems \textbf{11} (2020), 377--415.

\bibitem{LOO21}
N.L. Lundström, M.~Olofsson, and T.~\"Onskog, \emph{{Management strategies for run-of-river hydropower plants: an optimal switching approach}}, Optimization and Engineering (2021), 1--25.

\bibitem{LyVP07}
V.~Ly~Vath and H.~Pham, \emph{Explicit solution to an optimal switching problem in the two-regime case}, SIAM J. Control Optim. \textbf{46} (2007), no.~2, 395--426. \MR{2309034}

\bibitem{Mar16}
R.~Martyr, \emph{{Dynamic programming for discrete-time finite-horizon optimal switching problems with negative switching costs}}, Advances in Applied Probability \textbf{48} (2016), no.~3, 832 -- 847.

\bibitem{PPP04}
G.~Pagès, H.~Pham, and J.~Printems, \emph{{An Optimal Markovian Quantization Algorithm for Multidimensional Stochastic Control Problems}}, Stochastics and Dynamics \textbf{4} (2004), no.~4, 501 -- 545.

\bibitem{Pham09}
H.~Pham, \emph{{Continuous-time Stochastic control and Optimization with financial applications}}, Stochastic modelling and applied probability, Springer, 2009.

\bibitem{Rog02}
L.~Rogers, \emph{{Monte Carlo valuation of American options}}, Mathematical Finance \textbf{12} (2002), 271--286.

\bibitem{TY_99}
S.~Tang and J.~Yong, \emph{Finite horizon stochastic optimal switching and impulse controls with a viscosity solution approach}, Stoch. and Stoch. Rep. \textbf{45} (1999), 145--176.

\bibitem{Til93}
J.~Tilley, \emph{{Valuing American Options in a Path Simulation Model}}, Transactions of the Society of Actuaries \textbf{45} (1993), 83--104.

\bibitem{TV99}
J.~Tsitsiklis and B.~Van~Roy, \emph{{Optimal stopping of Markov processes: Hilbert space theory, approximation algorithms, and an application to pricing high-dimensional financial derivatives}}, IEEE Transactions on Automatic Control \textbf{44} (1999), 1840--1851.

\end{thebibliography}

\end{document}